\documentclass[leqno]{article}

\PassOptionsToPackage{%
	style	= alphabetic%
}{biblatex}
\usepackage{geometry}
\usepackage[hidelinks]{hyperref}
\hypersetup{
	colorlinks,
	linkcolor={blue},
	citecolor={ForestGreen},
	urlcolor={blue}
}

\usepackage{graphicx}
\usepackage[font = normal, labelfont = sf]{subcaption}
\usepackage[font = normal, labelfont = sf, labelsep = period, singlelinecheck = false, list = off]{caption}
\usepackage[UKenglish]{babel}
\usepackage{amsmath, amsthm, amssymb, mathrsfs, bm, mathtools}
\usepackage{wasysym}
\allowdisplaybreaks

\usepackage{titlesec}
\usepackage{xifthen}
\usepackage{xspace}

\usepackage{xparse}
\usepackage{titlesec}
\titleformat{\title}
{\sffamily \Huge \bfseries \boldmath}{}{}{}
\titleformat{\section}
{\sffamily \Large \bfseries \boldmath}{\thesection}{1em}{}
\titleformat{\subsection}
{\sffamily \large \bfseries \boldmath}{\thesubsection}{1em}{}
\titleformat{\subsubsection}
{\sffamily \normalsize \bfseries \boldmath}{\thesubsubsection}{1em}{}
\titleformat{\paragraph}[runin]
{\sffamily \normalsize \bfseries \boldmath}{\theparagraph}{1em}{}
\titleformat{\subparagraph}[runin]
{\sffamily \normalsize \bfseries \boldmath}{\thesubparagraph}{1em}{}
\usepackage{enumitem}

\usepackage{scrextend}

\setlist[enumerate]{%
	topsep	= \medskipamount,
	itemsep = 0pt,
	label	= \ensuremath{(\alph*)}
}
\setlist[itemize]{%
	topsep	= \medskipamount,
	itemsep	= 0pt,
	label	= \bcdot
}
\setlist[description]{%
	topsep	= \medskipamount,		% space before start / after end of list
	itemsep	= \medskipamount,		% space between items
	font	= {\mdseries\itshape},	% set the label font
}

\newlist{ranlist}{enumerate}{3}
\setlist[ranlist,1]{
	label=(\roman*) }
\setlist[ranlist,2]{
	label=(\textit{\alph*}),
	ref=(\roman{ranlisti}.\textit{\alph*})	}
\setlist[ranlist,3]{
	label=\arabic*.,
	ref=(\roman{ranlisti}.\textit{\alph{ranlistii}}.\arabic*)	}
\newcommand{\negphantom}[1]{\ifmmode\settowidth{\dimen0}{$#1$}\else\settowidth{\dimen0}{#1}\fi\hspace*{-\dimen0}}

\newenvironment{center-small}
	{\par \centering \smallskip}
	{\par \smallskip \noindent}

\usepackage[dvipsnames,hyperref]{xcolor}
\definecolor{darkorange}{rgb}{1.0, 0.55, 0.0}

\newcommand{\Quad}[1]{
	\mathchoice
	{\quad\text{#1}\quad}%	\displaystyle
	{\text{ #1 }}%			\textsyle
	{\text{ #1 }}%			\scriptstyle
	{\text{ #1 }}%			\scriptscriptstyle
}

\newcommand{\Qand}{\Quad{and}}
\newcommand{\Qas}{\Quad{as}}

\newcommand{\Qfor}{\Quad{for}}
\newcommand{\Qforall}{\Quad{for all}}

\newcommand{\Qif}{\Quad{if}}

\newcommand{\Qwhere}{\Quad{where}}
\newcommand{\Qwhen}{\Quad{when}}
\newcommand{\Qwith}{\Quad{with}}

\newcommand{\ONE}     {\bm1}

\newcommand{\oneb} [1]{\bm1\bigl\{ #1 \bigr\}}

\let\originalexp\exp
\let\exp\relax
\DeclareRobustCommand{\exp} [1]{\originalexp(#1)}
\newcommand{\expb} [1]{\originalexp\bigl( #1 \bigr)}
\newcommand{\expB} [1]{\originalexp\Bigl( #1 \Bigr)}

\newcommand{\bcdot}{\ensuremath{\bm{\cdot}}}
\newcommand{\cq}{\coloneqq}
\newcommand{\abs}  [1]{| #1 |}

\newcommand{\rbr} [1]{ ( #1 ) }
\newcommand{\rbb} [1]{\bigl( #1 \bigr)}

\newcommand{\bra} [1]{ \{ #1 \} }
\newcommand{\brb} [1]{\bigl\{ #1 \bigr\}}

\newcommand{\floor}  [1]{\lfloor #1 \rfloor}

\newcommand{\midb}{\bigm|}

\newcommand{\Oh}  [1]{\mathcal{O}( #1 )}

\newcommand{\oh}  [1]{o( #1 )}

\newcommand{\pr}[2][]{
	\mathchoice
	{\ifthenelse{\isempty{#1}}
		{\mathbb{P}\bigl(#2\bigr)}
		{\mathbb{P}_{#1}\bigl(#2\bigr)}}%	\displaystyle
	{\ifthenelse{\isempty{#1}}
		{\mathbb{P}(#2)}
		{\mathbb{P}_{#1}(#2)}}%	\textsyle
	{\ifthenelse{\isempty{#1}}
		{\mathbb{P}(#2)}
		{\mathbb{P}_{#1}(#2)}}%	\scriptstyle
	{\ifthenelse{\isempty{#1}}
		{\mathbb{P}(#2)}
		{\mathbb{P}_{#1}(#2)}}%	\scriptscriptstyle
}
\newcommand{\prt}[2][]{
	\ifthenelse{\equal{}{#1}}
	{\mathbb{P}( #2 )}
	{\mathbb{P}_{#1}( #2 )}
}
\newcommand{\prb}[2][]{
	\ifthenelse{\equal{}{#1}}
	{\mathbb{P}\bigl( #2 \bigr)}
	{\mathbb{P}_{#1}\bigl( #2 \bigr)}
}
\newcommand{\prB}[2][]{
	\ifthenelse{\equal{}{#1}}
	{\mathbb{P}\Bigl( #2 \Bigr)}
	{\mathbb{P}_{#1}\Bigl( #2 \Bigr)}
}
\newcommand{\prbb}[2][]{
	\ifthenelse{\equal{}{#1}}
	{\mathbb{P}\biggl( #2 \biggr)}
	{\mathbb{P}_{#1}\biggl( #2 \biggr)}
}
\newcommand{\prBB}[2][]{
	\ifthenelse{\equal{}{#1}}
	{\mathbb{P}\Biggl( #2 \Biggr)}
	{\mathbb{P}_{#1}\Biggl( #2 \Biggr)}
}
\newcommand{\prs}[2][]{
	\ifthenelse{\equal{}{#1}}
	{\mathbb{P}\left( #2 \right)}
	{\mathbb{P}_{#1}\left( #2 \right)}
}

\newcommand{\ex}[2][]{
	\mathchoice
	{\ifthenelse{\isempty{#1}}
		{\mathbb{E}\bigl(#2\bigr)}
		{\mathbb{E}_{#1}\bigl(#2\bigr)}}%	\displaystyle
	{\ifthenelse{\isempty{#1}}
		{\mathbb{E}(#2)}
		{\mathbb{E}_{#1}(#2)}}%	\textsyle
	{\ifthenelse{\isempty{#1}}
		{\mathbb{E}(#2)}
		{\mathbb{E}_{#1}(#2)}}%	\scriptstyle
	{\ifthenelse{\isempty{#1}}
		{\mathbb{E}(#2)}
		{\mathbb{E}_{#1}(#2)}}%	\scriptscriptstyle
}
\newcommand{\exb}[2][]{
	\ifthenelse{\equal{}{#1}}
	{\mathbb{E}\bigl( #2 \bigr)}
	{\mathbb{E}_{#1}\bigr( #2 \bigr)}
}
\newcommand{\exB}[2][]{
	\ifthenelse{\equal{}{#1}}
	{\mathbb{E}\Bigl( #2 \Bigr)}
	{\mathbb{E}_{#1}\Bigl( #2 \Bigr)}
}
\newcommand{\exbb}[2][]{
	\ifthenelse{\equal{}{#1}}
	{\mathbb{E}\biggl( #2 \biggr)}
	{\mathbb{E}_{#1}\biggl( #2 \biggr)}
}
\newcommand{\exBB}[2][]{
	\ifthenelse{\equal{}{#1}}
	{\mathbb{E}\Biggl( #2 \Biggr)}
	{\mathbb{E}_{#1}\Biggl( #2 \Biggr)}
}

\newcommand{\Varb}[2][]{
	\ifthenelse{\equal{}{#1}}
	{\mathbb{V}\textnormal{ar} \bigl(#2\bigr)}
	{\mathbb{V}\textnormal{ar}_{#1} \bigl(#2\bigr)}
}
\newcommand{\VAR}[2][]{
	\ifthenelse{\equal{}{#1}}
	{\textnormal{Var}(#2)}
	{\textnormal{Var}_{#1}(#2)}
}
\usepackage{calc}
\newlength{\halfplusheight}
\newcommand{\LIM}[1]{%
	\mathop{\raisebox{\halfplusheight}{\(\displaystyle\lim_{#1}\)}}%
}

\newcommand{\binomt}[2]{
	\mathchoice
	{\textstyle \binom{#1}{#2} \displaystyle}
	{\binom{#1}{#2}}
	{\binom{#1}{#2}}
	{\binom{#1}{#2}}
}

\NewDocumentCommand{\sumt}{mo}{%
	\mathchoice%
	{\textstyle \sum_{#1}\IfValueT{#2}{^{#2}} \displaystyle}%
	{\sum_{#1}\IfValueT{#2}{^{#2}}}%
	{\sum_{#1}\IfValueT{#2}{^{#2}}}%
	{\sum_{#1}\IfValueT{#2}{^{#2}}}%
}

\newcommand{\sumd}[2][]{
	\ifthenelse{\isempty{#1}}
		{\sum_{#2}}
		{\sum_{#2}^{#1}}
}

\newcommand{\intt}[2][]{
	\mathchoice
	{\ifthenelse{\isempty{#1}}
		{\textstyle \int_{#2}      \displaystyle}
		{\textstyle \int_{#2}^{#1} \displaystyle}}
	{\ifthenelse{\isempty{#1}}
		{\int_{#2}}
		{\int_{#2}^{#1}}}
	{\ifthenelse{\isempty{#1}}
		{\int_{#2}}
		{\int_{#2}^{#1}}}
	{\ifthenelse{\isempty{#1}}
		{\int_{#2}}
		{\int_{#2}^{#1}}}
}

\NewDocumentCommand{\prodt}{mo}{%
	\mathchoice%
	{\textstyle \prod_{#1}\IfValueT{#2}{^{#2}} \displaystyle}%
	{\prod_{#1}\IfValueT{#2}{^{#2}}}%
	{\prod_{#1}\IfValueT{#2}{^{#2}}}%
	{\prod_{#1}\IfValueT{#2}{^{#2}}}%
}

\newcommand{\prodd}[2][]{
	\ifthenelse{\isempty{#1}}
		{\prod_{#2}}
		{\prod_{#2}^{#1}}
}
\newcommand{\toinf}[1]{\ensuremath{#1\to\infty}}

\newcommand{\ninf}{\ensuremath{n\to\infty}}
\DeclareMathOperator{\Bern}{Bern}

\DeclareMathOperator{\dist}{\textnormal{dist}}

\newcommand{\st}{\:\textnormal{st}\:}

\newcommand{\mbn}{\mathbb{N}}

\newcommand{\mbr}{\mathbb{R}}

\newcommand{\mbz}{\mathbb{Z}}

\newcommand{\mcb}{\mathcal{B}}

\newcommand{\mcf}{\mathcal{F}}

\newcommand{\mci}{\mathcal{I}}

\newcommand{\mcs}{\mathcal{S}}

\newcommand{\mfA}{\mathfrak{A}}

\newcommand{\mfC}{\mathfrak{C}}

\newcommand{\eps}{\varepsilon}

\usepackage{manyfoot}
\SetFootnoteHook{\hspace*{-1.8em}}
\DeclareNewFootnote{bl}[gobble]
\newcommand{\blfootnote}[1]{\footnotebl{\sffamily#1}}
\def\IfAmpersandUseAlign#1#2&#3\EndIfAmpersandUseAlign%
	{%
		\if\relax\detokenize{#3}\relax
		\begin{equation*}%
		#1%
		\end{equation*}%
		\else
		\begin{align*}%
		#1%
		\end{align*}%
		\fi
	}
	\def\[#1\]%
	{%
		\IfAmpersandUseAlign{#1}#1&\EndIfAmpersandUseAlign
	}

\usepackage{eqparbox}

\usepackage{aliascnt}
\usepackage[capitalise]{cleveref}

\crefname{figure}{Figure}{Figures}

\numberwithin{equation}{section}
\numberwithin{figure}{section}

\crefformat{equation}{\textup{(#2#1#3)}}
\crefmultiformat{equation}{\textup{(#2#1#3}}{\textup{, #2#1#3)}}{\textup{, #2#1#3}}{\textup{, #2#1#3)}}
\crefrangeformat{equation}{\textup{(#3#1#4--#5#2#6)}}

\newenvironment{Proof}[1][\proofname]{%
	\proof[\upshape\bfseries\sffamily\boldmath#1]
}{\endproof}

\usepackage{etoolbox}
\usepackage{needspace}

\newtheoremstyle{sfsl}
{1\baselineskip}		% Space above
{1\baselineskip}		% Space below
{\slshape}				% Theorem body font
{}						% Indent amount
{\bfseries\sffamily}	% Theorem head font
{.}						% Punctuation after theorem head
{0.5em}					% Space after theorem head
{\thmname{#1}\thmnumber{ #2}\thmnote{ {\mdseries(#3)}}}
\newtheoremstyle{sfup}
{1\baselineskip}		% Space above
{1\baselineskip}		% Space below
{\upshape}				% Theorem body font
{}						% Indent amount
{\bfseries\sffamily}	% Theorem head font
{.}						% Punctuation after theorem head
{0.5em}					% Space after theorem head
{\thmname{#1}\thmnumber{ #2}\thmnote{ {\mdseries(#3)}}}
\theoremstyle{sfsl}

\newtheorem*{thm*}{Theorem}
\newtheorem{thm} {Theorem}[subsection]
\crefname{thm}{Theorem}{Theorems}

\newtheorem*{introthm*}{Theorem}
\newtheorem{introthm}{Theorem}

\crefname{introthm}{Theorem}{Theorems}

\newtheorem*{cor*}{Corollary}
\newaliascnt{cor}{thm}
\newtheorem{cor}[cor]{Corollary}
\aliascntresetthe{cor}
\crefname{cor}{Corollary}{Corollaries}

\newtheorem*{introcor*}{Corollary}

\crefname{introcor}{Corollary}{Corollaries}

\newtheorem*{introconj*}{Conjecture}

\crefname{introconj}{Conjecture}{Conjectures}

\newtheorem*{introques*}{Question}

\crefname{introques}{Question}{Questions}

\newtheorem*{lem*}    {Lemma}
\newaliascnt{lem}{thm}
\newtheorem{lem}[lem]{Lemma}
\aliascntresetthe{lem}
\crefname{lem}{Lemma}{Lemmas}

\newtheorem*{introlem*}{Lemma}

\crefname{introlem}{Lemma}{Lemmas}

\newtheorem*{prop*}    {Proposition}
\newaliascnt{prop}{thm}
\newtheorem{prop}[prop]{Proposition}
\aliascntresetthe{prop}
\crefname{prop}{Proposition}{Propositions}

\newtheorem*{clm*}    {Claim}
\newaliascnt{clm}{thm}

\aliascntresetthe{clm}
\crefname{clm}{Claim}{Claims}

\newtheorem*{defn*}    {Definition}
\newaliascnt{defn}{thm}
\newtheorem{defn}[defn]{Definition}
\aliascntresetthe{defn}
\crefname{defn}{Definition}{Definitions}

\newtheorem*{introdefn*}{Definition}
\newtheorem{introdefn}{Definition}

\crefname{introdefn}{Definition}{Definitions}

\newtheorem*{nota*}    {Notation}
\newaliascnt{nota}{thm}
\newtheorem{nota}[nota]{Notation}
\aliascntresetthe{nota}
\crefname{nota}{Notation}{Notations}

\newtheorem*{con*}    {Condition}
\newaliascnt{con}{thm}
\newtheorem{con}[con]{Condition}
\aliascntresetthe{con}
\crefname{con}{Condition}{Conditions}

\newtheorem*{alg*}{Algorithm}
\newaliascnt{alg}{thm}

\aliascntresetthe{alg}
\crefname{alg}{Algorithm}{Algorithms}

\newtheorem{innercustomgeneric}{\customgenericname}
\providecommand{\customgenericname}{}

\newcommand{\customgenname}{}

\newtheorem*{conj*}   {Conjecture}
\newaliascnt{conj}{thm}

\aliascntresetthe{conj}
\crefname{conj}{Conjecture}{Conjectures}

\newenvironment{conj-ind*}
	{\begin{quote}\textsf{\textbf{Conjecture.}}\slshape}
	{\end{quote}}
\newenvironment{conj-ind}
	{\begin{quote}\vspace{-\glueexpr\baselineskip+\topsep}\begin{customconj}}
	{\end{customconj}\end{quote}}

\newenvironment{question-ind*}
	{\begin{quote}\textsf{\textbf{Question.}}\slshape}
	{\end{quote}}
\newenvironment{question-ind}
	{\begin{quote}\vspace{-\glueexpr\baselineskip+\topsep}\begin{customquestion}}
	{\end{customquestion}\end{quote}}

\newenvironment{openproblem-ind*}
	{\begin{quote}\textsf{\textbf{Open Problem.}}\slshape}
	{\end{quote}}
\newenvironment{openproblem-ind}
	{\begin{quote}\vspace{-\glueexpr\baselineskip+\topsep}\begin{customopenproblem}}
	{\end{customopenproblem}\end{quote}}

\newtheorem*{hypothesis*}{Hypothesis}

\newtheorem*{hyp*}{Hypothesis}

\crefname{hyp}{Hypothesis}{Hypotheses}

\newaliascnt{rmk}{thm}

\aliascntresetthe{rmk}
\newtheorem*{rmk*}{Remark}

\theoremstyle{sfup}

\newaliascnt{defnT}{thm}

\aliascntresetthe{defnT}
	
\crefname{defn} {Definition}{Definitions}
\crefname{defnT}{Definition}{Definitions}

\newtheorem*{defnTT}{Definition}
\newenvironment{defnt*}
	{\pushQED{\qed}\defnTT}
	{\popQED\enddefnTT}

\newaliascnt{rmkT}{thm}
\newtheorem{rmkT}[rmkT]{Remark}
\aliascntresetthe{rmkT}
	\newenvironment{rmkt}
	{\pushQED{\qed}\rmkT}
	{\popQED\endrmkT}
\crefname{rmk} {Remark}{Remarks}
\crefname{rmkT}{Remark}{Remarks}

\newtheorem*{rmkTT}{Remark}
\newenvironment{rmkt*}
	{\pushQED{\qed}\rmkTT}
	{\popQED\endrmkTT}

\newaliascnt{rmks}{thm}

\aliascntresetthe{rmks}
\newaliascnt{rmksT}{thm}

\aliascntresetthe{rmksT}

\crefname{rmks} {Remarks}{Remarks}
\crefname{rmksT}{Remarks}{Remarks}

\newtheorem*{rmks*} {Remarks}
\newtheorem*{rmksTT}{Remarks}
\newenvironment{rmkst*}
	{\pushQED{\qed}\rmksTT}
	{\popQED\endrmksTT}

\crefname{intrormk} {Remark}{Remarks}
\crefname{intrormkT}{Remark}{Remarks}

\newtheorem*{intrormk*} {Remark}
\newtheorem*{intrormkTT}{Remark}
\newenvironment{intrormkt*}
	{\pushQED{\qed}\intrormkTT}
	{\popQED\endintrormkTT}

\newaliascnt{exm}{thm}

\aliascntresetthe{exm}
\newaliascnt{exmT}{thm}

\aliascntresetthe{exmT}

\crefname{exm} {Example}{Examples}
\crefname{exmT}{Example}{Examples}

\newtheorem*{exm*} {Example}
\newtheorem*{exmTT}{Lemma}
	\newenvironment{exmt*}
	{\pushQED{\qed}\exmTT}
	{\popQED\endexmTT}

\newaliascnt{conT}{thm}

\aliascntresetthe{conT}
\crefname{conT}{Condition}{Conditions}

\newtheorem*{note*} {Note}
\newtheorem*{noteTT}{Note}
	\newenvironment{notet*}
	{\pushQED{\qed}\noteTT}
	{\popQED\endnoteTT}


\newcounter{parentnumber}

\makeatletter
\newenvironment{subtheorem-num}[1]{%
	\def\subtheoremcounter{#1}%
	\refstepcounter{#1}%
	\protected@edef\theparentnumber{\csname the#1\endcsname}%
	\setcounter{parentnumber}{\value{#1}}%
	\setcounter{#1}{0}%
	\expandafter\def\csname the#1\endcsname{\theparentnumber.\arabic{#1}}%
	\expandafter\def\csname theH#1\endcsname{thm.\theparentnumber.\arabic{#1}}%
	\unskip\ignorespaces
}{%
	\setcounter{\subtheoremcounter}{\value{parentnumber}}%
	\ignorespacesafterend
}
\makeatother
\makeatletter
\let\save@mathaccent\mathaccent
\newcommand*\if@single[3]{%
  \setbox0\hbox{${\mathaccent"0362{#1}}^H$}%
  \setbox2\hbox{${\mathaccent"0362{\kern0pt#1}}^H$}%
  \ifdim\ht0=\ht2 #3\else #2\fi
  }
\newcommand*\rel@kern[1]{\kern#1\dimexpr\macc@kerna}
\newcommand*\widebar[1]{\@ifnextchar^{{\wide@bar{#1}{0}}}{\wide@bar{#1}{1}}}
\newcommand*\wide@bar[2]{\if@single{#1}{\wide@bar@{#1}{#2}{1}}{\wide@bar@{#1}{#2}{2}}}
\newcommand*\wide@bar@[3]{%
  \begingroup
  \def\mathaccent##1##2{%
    \let\mathaccent\save@mathaccent
    \if#32 \let\macc@nucleus\first@char \fi
    \setbox\z@\hbox{$\macc@style{\macc@nucleus}_{}$}%
    \setbox\tw@\hbox{$\macc@style{\macc@nucleus}{}_{}$}%
    \dimen@\wd\tw@
    \advance\dimen@-\wd\z@
    \divide\dimen@ 3
    \@tempdima\wd\tw@
    \advance\@tempdima-\scriptspace
    \divide\@tempdima 10
    \advance\dimen@-\@tempdima
    \ifdim\dimen@>\z@ \dimen@0pt\fi
    \rel@kern{0.6}\kern-\dimen@
    \if#31
      \overline{\rel@kern{-0.6}\kern\dimen@\macc@nucleus\rel@kern{0.4}\kern\dimen@}%
      \advance\dimen@0.4\dimexpr\macc@kerna
      \let\final@kern#2%
      \ifdim\dimen@<\z@ \let\final@kern1\fi
      \if\final@kern1 \kern-\dimen@\fi
    \else
      \overline{\rel@kern{-0.6}\kern\dimen@#1}%
    \fi
  }%
  \macc@depth\@ne
  \let\math@bgroup\@empty \let\math@egroup\macc@set@skewchar
  \mathsurround\z@ \frozen@everymath{\mathgroup\macc@group\relax}%
  \macc@set@skewchar\relax
  \let\mathaccentV\macc@nested@a
  \if#31
    \macc@nested@a\relax111{#1}%
  \else
    \def\gobble@till@marker##1\endmarker{}%
    \futurelet\first@char\gobble@till@marker#1\endmarker
    \ifcat\noexpand\first@char A\else
      \def\first@char{}%
    \fi
    \macc@nested@a\relax111{\first@char}%
  \fi
  \endgroup
}
\makeatother

\usepackage{xparse}
\ExplSyntaxOn
\NewDocumentCommand{\mref}{m}{\quinn_mref:n {#1}}
\seq_new:N \l_quinn_mref_seq
\cs_new:Npn \quinn_mref:n #1
{
	\seq_set_split:Nnn \l_quinn_mref_seq { , } { #1 }
	\seq_pop_right:NN \l_quinn_mref_seq \l_tmpa_tl
	( % print the left bracket
	\seq_map_inline:Nn \l_quinn_mref_seq
	{ \ref{##1},\nobreakspace } % print the first references
	\exp_args:NV \ref \l_tmpa_tl % print the last or only one
	) % print the right bracket
}
\ExplSyntaxOff
\usepackage[doi=false,isbn=false,url=false,
	hyperref=auto,
	sorting=nyt,
	useprefix=false,
	maxnames=10,
	maxcitenames=3,
	backend=biber,
	texencoding=auto,
	giveninits=true,
	block=space,
]{biblatex}

\renewbibmacro*{begentry}{\midsentence}
\makeatletter
\AtBeginDocument{\toggletrue{blx@useprefix}}
\makeatother

\DefineBibliographyStrings{english}{%
	andothers = {et al}
}

\DeclareFieldFormat{eprint:arxiv}{%
	\em \href{https://arxiv.org/abs/#1}{arXiv:\allowbreak #1}}

\DeclareFieldFormat{eprint:mrnumber}{%
	\href{http://www.ams.org/mathscinet-getitem?mr=MR#1}{MR\allowbreak #1}}

\DeclareFieldFormat{eprint:jstor}{%
	\href{http://www.jstor.org/stable/#1}{JSTOR\allowbreak #1}}

\DeclareFieldFormat{eprint:customeprint}{%
	\em Available at \upshape \ttfamily \href{https://#1}{#1}}

\DeclareFieldFormat{eprint:inprep}{%
	\em In preparation}

\DeclareFieldFormat{eprint:note}{%
	\em {#1}}

\DeclareFieldFormat{eprint:onarxiv}{%
	\em Available on arXiv}

\DeclareFieldFormat{eprint:toappear}{%
	\mbox{\em To appear}}

\DeclareSourcemap{
	\maps[datatype=bibtex]{
		\map{
			\step[fieldsource=mrnumber,		fieldtarget=eprint, final]
			\step[fieldset=eprinttype,		fieldvalue=mrnumber]
		}
		\map{
			\step[fieldsource=arxiv,		fieldtarget=eprint, final]
			\step[fieldset=eprinttype,		fieldvalue=arxiv]
		}
		\map{
			\step[fieldsource=jstor,		fieldtarget=eprint, final]
			\step[fieldset=eprinttype,		fieldvalue=jstor]
		}
		\map{
			\step[fieldsource=customeprint,	fieldtarget=eprint, final]
			\step[fieldset=eprinttype,		fieldvalue=customeprint]
		}
		\map{
			\step[fieldsource=inprep,		fieldtarget=eprint, final]
			\step[fieldset=eprinttype,		fieldvalue=inprep]
		}
		\map{
			\step[fieldsource=note,			fieldtarget=eprint, final]
			\step[fieldset=eprinttype,		fieldvalue=note]
		}
		\map{
			\step[fieldsource=onarxiv,		fieldtarget=eprint, final]
			\step[fieldset=eprinttype,		fieldvalue=onarxiv]
		}
		\map{
			\step[fieldsource=toappear,		fieldtarget=eprint, final]
			\step[fieldset=eprinttype,		fieldvalue=toappear]
		}
	}
}

\DeclareFieldFormat{doi}{%
	\href{https://doi.org/#1}{DOI}%
}

\DeclareFieldFormat{url}{%
	\href{https://#1}{\texttt{#1}}%
}

\DeclareFieldFormat{comments}{%
	\em #1%
}

\DeclareFieldFormat
	[article,inbook,incollection,inproceedings,patent,thesis,unpublished]
	{title}{{#1\isdot}}
\DeclareFieldFormat
	[article,book,inbook,incollection,inproceedings,patent,thesis,unpublished, online]
	{date}{\mkbibparens{#1}}
\DeclareFieldFormat
	[article,book,inbook,incollection,inproceedings,patent,thesis,unpublished]
	{volume}{\mkbibbold{#1}}
\DeclareFieldFormat
	{pages}{\mkbibparens{#1}}

\DeclareFieldFormat{edition}{%
	\ifinteger{#1}
	{\mkbibordedition{#1}~\bibstring{edition}\addcomma}
	{#1~\bibstring{edition}\addcomma}}

\renewbibmacro*{volume+number+eid}{%
	\printfield{volume}%
\setunit*{\adddot}%
	\printfield{number}%
\setunit{\space}%
	\printfield{eid}%
}

\DeclareBibliographyDriver{article}{%
	\usebibmacro{bibindex}%
	\usebibmacro{begentry}%
	\usebibmacro{author}%
\setunit{\addspace}%
	\usebibmacro{date}%
\newunit\newblock
	\usebibmacro{title}%
\newunit\newblock
	\printfield{journaltitle}\addperiod%
\setunit*{\addspace}%
	\usebibmacro{volume+number+eid}%
\setunit*{\addspace}\newblock
	\printfield{pages}
\setunit*{\addspace}%\newblock
	\printfield{comments}%
	\usebibmacro{eprint}%
\setunit*{\addspace}%
	\printfield{doi}%
	\usebibmacro{finentry}%
}

\DeclareBibliographyDriver{online}{%
	\usebibmacro{bibindex}%
	\usebibmacro{begentry}%
	\usebibmacro{author}%
\setunit{\addspace}%
	\usebibmacro{date}%
\newunit\newblock
	\usebibmacro{title}%
\newunit\newblock
	\usebibmacro{eprint}%
	\usebibmacro{finentry}%
}

\DeclareBibliographyDriver{book}{%
	\usebibmacro{bibindex}%
	\usebibmacro{begentry}%
	\usebibmacro{author}%
\setunit{\addspace}\newblock
	\usebibmacro{date}%
\newunit\newblock
	\usebibmacro{title}%
\setunit*{\addspace}\newblock
	\printfield{edition}%
\newunit\newblock
	\printlist{publisher}%\addcomma
\setunit*{\addspace}%
	\printfield{volume}%
\setunit*{\addspace}\newblock%
	\printfield{comments}%
	\usebibmacro{eprint}%
\setunit*{\addspace}
	\printfield{doi}
	\usebibmacro{finentry}%
}

\DeclareBibliographyDriver{thesis}{%
	\usebibmacro{bibindex}%
	\usebibmacro{begentry}%
	\usebibmacro{author}%
\setunit{\addspace}\newblock
	\usebibmacro{date}%
\newunit\newblock
	\usebibmacro{title}.%
\setunit*{\addspace}\newblock
	\space Thesis, \printlist{institution}
	\usebibmacro{eprint}%
	\printfield{comments}%
\setunit*{\addspace}
	\printfield{doi}%
	\usebibmacro{finentry}%
}

\DeclareBibliographyDriver{inproceedings}{%
	\usebibmacro{bibindex}%
	\usebibmacro{begentry}%
	\usebibmacro{author}%
\setunit{\addspace}%
	\usebibmacro{date}%
\newunit\newblock
	\usebibmacro{title}%
\newunit\newblock
	\printfield{booktitle}\addcomma%
\setunit*{\addspace}%
	\printfield{series}\addcomma%
\setunit*{\addspace}\newblock
	\usebibmacro{editor}\addcomma
\setunit*{\addspace}\newblock
	\printlist{publisher}
\setunit*{\addspace}%
	\printfield{volume}%
\setunit*{\addspace}%
	\printfield{pages}
\setunit*{\addspace}%\newblock
	\usebibmacro{eprint}%
	\printfield{comments}%
\setunit*{\addnnspace}
	\printfield{doi}
	\usebibmacro{finentry}%
}

\DeclareBibliographyDriver{inbook}{%
	\usebibmacro{bibindex}%
	\usebibmacro{begentry}%
	\usebibmacro{author}%
\setunit{\addspace}%
	\usebibmacro{date}%
\newunit\newblock
	\usebibmacro{title}%
\newunit\newblock
	\printfield{booktitle}\addcomma%
\setunit*{\addspace}%
	\printfield{series}\addcomma%
\setunit*{\addspace}\newblock
	\usebibmacro{editor}\addcomma
\setunit*{\addspace}\newblock
	\printlist{publisher}%\addcomma%
\setunit*{\addspace}%
	\printfield{volume}%
\setunit*{\addspace}%
	\printfield{pages}
\setunit*{\addspace}%\newblock
	\usebibmacro{eprint}%
	\printfield{comments}%
\setunit*{\addspace}
	\printfield{doi}
	\usebibmacro{finentry}%
}

\DeclareBibliographyDriver{incollection}{%
	\usebibmacro{bibindex}%
	\usebibmacro{begentry}%
	\usebibmacro{author}%
\setunit{\addspace}%
	\usebibmacro{date}%
\newunit\newblock
	\usebibmacro{title}%
\newunit\newblock
	\printfield{booktitle}\addcomma%
\setunit*{\addspace}%
	\printfield{series}\addcomma%
\setunit*{\addspace}\newblock
	\printlist{publisher}%\addcomma%
\setunit*{\addspace}%
	\printfield{volume}%
\setunit*{\addspace}%
	\printfield{pages}
\setunit*{\addspace}%\newblock
	\usebibmacro{eprint}%
	\printfield{comments}%
\setunit*{\addspace}
	\printfield{doi}
	\usebibmacro{finentry}%
}

\AtEveryBibitem{%
	\clearfield{day}%
	\clearfield{month}%
}

\DeclareNameAlias{sortname}{given-family}
\DeclareNameAlias{default}{given-family}

\newcommand{\coi} [1]{\mathopen[ #1 \mathclose)}

\newcommand{\whp}{\textsf{whp}\xspace}
\newcommand{\wrt}{\textsf{wrt}\xspace}

\newcommand{\bx}{\mathcal Q}
\newcommand{\bbx}{{\widebar{\mathcal Q}}{}}

\NewDocumentCommand{\pers}{smoo}{%
	\IfBooleanT{#1}{\widebar}%
	{\mathcal P}%
	_{#2}%
	\IfValueT{#3}{(#3\IfValueT{#4}{; #4})}%
}

\NewDocumentCommand{\gevo}{smoo}{%
	\IfBooleanT{#1}{\widebar}%
	{\mathcal G}%
	_{#2}%
	\IfValueT{#3}{(#3\IfValueT{#4}{; #4})}%
}

\newcommand{\cyl}{\mathcal C}

\newcommand{\kk}{k}

\newcommand{\SEQidx}{}
\NewDocumentCommand{\SEQ}{smo}{%
	\renewcommand{\SEQidx}{\IfValueTF{#3}{#3}{\kk}}%
	(#2\IfBooleanF{#1}{_{\SEQidx}})_{\SEQidx \in \mathbb N}%
}
\newcommand{\SEQall}{(\AA_\kk, \BB_\kk, \LL_\kk, \TT_\kk)_{\kk \in \mbn}}

\NewDocumentCommand{\SEQin}{s}{%
	\ensuremath{\SEQall \in \mcs\IfBooleanT{#1}{^\star}}\xspace%
}

\newcommand{\PRODstart}{}
\newcommand{\PRODend}{}
\NewDocumentCommand{\PROD}{smoo}{%
	\renewcommand{\PRODstart}{\IfValueTF{#3}{#3}{1}}%
	\renewcommand{\PRODend}{\IfValueTF{#4}{#4}{\kk}}%
	\IfBooleanT{#1}{(}%
		#2_{\PRODstart} \cdots #2_{\PRODend}%
	\IfBooleanT{#1}{)}%
}
\renewcommand{\AA}{A}

\newcommand{\BB}{B}
\newcommand{\cc}{c}
\newcommand{\CC}{C}
\newcommand{\dd}{d}

\newcommand{\ff}{f}

\newcommand{\ii}{i}

\newcommand{\jj}{j}

\newcommand{\KK}{K}
\newcommand{\LL}{L}
\newcommand{\mm}{m}
\newcommand{\MM}{M}
\newcommand{\nn}{n}
\newcommand{\NN}{N}
\newcommand{\pp}{p}
\newcommand{\PP}{P}
\newcommand{\qq}{q}
\newcommand{\QQ}{Q}
\newcommand{\rr}{r}

\newcommand{\RR}{R}

\renewcommand{\SS}{S}
\renewcommand{\tt}{t}
\newcommand{\TT}{T}
\newcommand{\uu}{u}
\newcommand{\UU}{U}
\newcommand{\vv}{v}
\newcommand{\VV}{V}

\newcommand{\xx}{x}
\newcommand{\XX}{X}
\newcommand{\yy}{y}
\newcommand{\YY}{Y}
\newcommand{\zz}{z}
\newcommand{\ZZ}{Z}

\NewDocumentCommand{\scale}{sm}{%
	scale-\ensuremath{%
		\IfBooleanT{#1}{(}%
			#2%
		\IfBooleanT{#1}{)}%
	}\xspace%
}

\NewDocumentCommand{\Scale}{sm}{%
	Scale-\ensuremath{%
		\IfBooleanT{#1}{(}%
			#2%
		\IfBooleanT{#1}{)}%
	}\xspace%
}

\NewDocumentCommand{\scales}{sm}{%
	scale \ensuremath{%
		\IfBooleanT{#1}{(}%
			#2%
		\IfBooleanT{#1}{)}%
	}\xspace%
}

\NewDocumentCommand{\Scales}{sm}{%
	Scale \ensuremath{%
		\IfBooleanT{#1}{(}%
			#2%
		\IfBooleanT{#1}{)}%
	}\xspace%
}

\newcommand{\nbhd}{\mathcal N}
\NewDocumentCommand{\norm}{mo}{%
	\mathopen\| #1 \mathclose\|%
	\IfValueT{#2}{_{#2}}
}

\newcommand{\kkinn}{{\kk \in \mbn}}

\NewDocumentCommand{\SP}{mmo}{%
	\operatorname{SP}_{#1}(#2%
	\IfValueT{#2}{; #3}%
	)%
}

\NewDocumentCommand{\expand}{soo}{%
	\ensuremath{%
		\mathcal E%
		\IfValueT{#3}{_{#3}}%
		\IfValueT{#2}{\IfBooleanT{#1}{\bigl}(#2\IfBooleanT{#1}{\bigr})}%
	}%
}
\NewDocumentCommand{\almost}{oo}{%
	\ensuremath{%
		\mathcal A%
		\IfValueT{#2}{_{#2}}%
		\IfValueT{#1}{(#1)}%
	}%
}
\NewDocumentCommand{\almostb}{oo}{%
	\ensuremath{%
		\mathcal A%
		\IfValueT{#2}{_{#2}}%
		\IfValueT{#1}{\bigl(#1\bigr)}%
	}%
}

\NewDocumentCommand{\face}{ooo}{%
	\ensuremath{%
		\mathcal F%
		\IfValueT{#1}{_{#1}}
		\IfValueT{#2}{^{\mathrm{#2}}}%
		\IfValueT{#3}{(#3)}%
	}%
}

\title{\sffamily%
	Bootstrap Percolation with Recovery
}
\author{\sffamily Sam Olesker-Taylor\and \sffamily Alexandre Stauffer}
\date{}

\begin{document}

\maketitle

\blfootnote{%
\hspace*{1em}%
	Alexandre Stauffer,\quad%
	\href{mailto:a.stauffer@kcl.ac.uk}{a.stauffer@kcl.ac.uk}
\\
	Department of Mathematics, King's College London, UK
\smallskip
\\\hspace*{1em}%
	Sam Olesker-Taylor,\quad%
	\href{mailto:oleskertaylor.sam@gmail.com}{oleskertaylor.sam@gmail.com}%
\\
	\begin{tabular}{@{}l@{\quad}l@{}}
		Department of Statistics, University of Warwick, UK & (most recent affiliation) \\
		Department of Mathematical Sciences, University of Bath, UK & (affiliation at the time of the research) \\
		Statistical Laboratory, DPMMS, University of Cambridge, UK & (hosted at the time of the research)
	\end{tabular}
\smallskip
\\\hspace*{1em}%
	Part of this research was supported by the EPSRC Early Career Fellowship EP/N004566/1.
}

\vspace{-7ex}

\renewcommand{\abstractname}{\sffamily Abstract}

\begin{abstract}\noindent
We consider a bootstrap percolation process with recovery, starting from an iid $\operatorname{Bernoulli}(p)$ configuration of infected sites on the $d$-dimensional lattice $\mathbb Z^d$.
Each susceptible site becomes infected at rate $1$ if it has at least two infected neighbours, whilst infected sites recover at~rate~$\mu$.

We show that, for $d \ge 3$, if $\mu$ is below an absolute constant, then the infection survives locally almost surely for every density $p > 0$.
The uniformity in $p$ does not hold when $d = 2$:
    given $p > 0$, we show, as does \cite{HT:kcm-out-of-equilibrium}, local survival if $\mu < \mu_0(p)$;
    given $\mu > 0$, \textcite{C:two-choice-d2} proves local extinction if $p < p_0(\mu)$.
The same results hold for a two-choice variant of the contact process and a fact-checking rumour spreading process, in which a site believes in the rumour transmitted by a neighbour only if another randomly chosen neighbour also believes~it.

Our proofs develop a multi-scale argument with a novel twist:
	the growth of an infected droplet relies not only on the existence of smaller infected droplets but also on their long-term survival;
	this requires a dynamic control of such droplets.
\end{abstract}

\small
\begin{quote}
\begin{description}[itemsep=0pt]
	\item [Keywords:]
	bootstrap percolation,
	contact process;
	survival,
	extinction;
	multi-scale analysis
	
	\item [MSC 2020 subject classifications:]
	60K35, 82C22;
	60J27, 91D30
	
	\item [Acknowledgements:]
	We thank especially Ivailo Hartarsky for in-depth discussions and insight
    
    \item [AI use statement:]
    The write-up and proofs were fully human-generated in the first place, from the introduction to the technicalities.
    AI was then used to proofread the final paper
\end{description}
\end{quote}
\normalsize

%05C12: Distance in graphs
%05C48: Expander graphs
%05C80:	Random graphs
%05C81:	Random walks on graphs

%20C15: Ordinary representations and characters
%20C30: Representations of finite symmetric groups

%42A61: Probilistic methods in Fourier analysis

%43A30: Fourier and Fourier-Stieltjes transforms on non-Abelian groups and on semigroups, etc
%43A65: Representations of groups, semigroups, etc
%43A75: Analysis on specific compact groups
%43A90: Spherical functions (in Abstract harmonic analysis)

%60B15: Probability measures on groups or semigroups, Frouier transforms, factorization
%60C05: Combinatorial probability
%60J10: Markov chains (discrete-time Markov processes on discrete state spaces)
%60J20: Applications of Markov chains and discrete-time Markov processes on general state spaces
%60J27:	Continuous-time Markov processes on discrete state spaces
%60K37:	Processes in random environments

\vspace{-1ex}

\vfill
\sffamily
\boldmath

\setcounter{tocdepth}{2}
\tableofcontents

\unboldmath
\normalfont

% \newcommand{\sectionbreak}{\clearpage}

%\romannumbering

\newpage
\section{Introduction}
\label{sec:intro}

We study a variant of the well-known and well-studied \textit{bootstrap percolation} on $\mbz^\dd$ in which
	a vertex gets \textit{activated}, say at rate $1$, if it has at least two neighbours which are active.
The case of initialisation by independent site percolation with probability $\pp$ on $\mbz^\dd$ or on finite subsets of $\mbz^\dd$ is the most studied by far.
It is a famous result that bootstrap percolation on $\mbz^\dd$ initialised from an arbitrary uniform density $\pp$ eventually takes over the entire lattice \cite{E:bootstrap-supercritical-2d,S:bootstrap-supercritical-alld}:
	every vertex becomes active at some point.

We add \textit{deactivation}:
	an active vertex \textit{deactivates} autonomously, say at rate $\mu \in (0, \infty)$.
It is easy to see that if $\mu$ is large enough, then the set of active vertices goes \textit{extinct locally}---ie, any finite subset of $\mbz^\dd$ will become void of active vertices after a finite time, 
and will remain so thereafter.
The main question is whether, for all $\mu$ small enough, we obtain a similar result as that of standard bootstrap percolation: namely, the occurrence of \textit{local survival}---ie, the origin is active (or infected) for an unbounded set of times---for all initial densities $\pp > 0$.

The answer turns out to be more delicate, and depends on the dimension.
Our main contribution is to prove that the process survives locally in dimension $\dd \ge 3$ if the deactivation rate $\mu$ is smaller than an absolute constant.
The uniformity in $\pp > 0$ does not exist when $\dd = 2$:
    we establish local survival only when $\mu > 0$ is small enough in terms of $\pp > 0$,
    as did \textcite{HT:kcm-out-of-equilibrium};
    \textcite{C:two-choice-d2} established local \emph{extinction} when $\mu > 0$ is fixed first and then $\pp > 0$ is chosen small.

\subsection{Bootstrap Percolation with Recovery}
\label{sec:intro:model}
	
We now describe precisely bootstrap percolation and then our adjustment.

\begin{introdefn*}[Bootstrap Percolation]
	Let $\dd \in \mbn$; the ambient space is $\mbz^\dd$.
	Initialise the \textit{active set} arbitrarily in $\mbz^\dd$.
	Say that a vertex is \textit{susceptible} if it has at least two $\ell_1$-neighbours in the current active set.
	A single \textit{bootstrap-expansion} step adds all currently-susceptible vertices to the active~set.
\end{introdefn*}

%The case of initialisation by independent site percolation with probability $\pp$ on $\mbz^\dd$, ie $\Bern(\mbz^\dd, \pp)$, is the most studied by far.
%It is a famous result that independent bootstrap $\pp$-percolation on $\mbz^\dd$ is supercritical for \emph{any} $\pp > 0$ when $\dd \ge 2$:
%	every vertex eventually becomes active, almost surely.
%The model is also studied on finite boxes in $\mbz^\dd$ ($\dd \ge 2$) where, of course, such an almost sure result does not hold.
%We detail historical results later in the introduction.

The variation which we consider is twofold.
	One, we do not add \emph{all} currently-susceptible vertices in a single step; rather, each joins independently at an exponential rate $1$.
	Two, we allow the activated vertices to deactivate, ie be removed from the active set, autonomously at rate $\mu$.
%We think of this as \textit{infected} and \textit{recovered}, rather than \textit{non-}/\textit{active}.

\begin{introdefn*}[Bootstrap Percolation with Recovery]
	Let $\dd \in \mbn$; the ambient space is $\mbz^\dd$.
	Let $\mu \in (0, \infty)$.
	Initialise the active set arbitrarily in $\mbz^\dd$.
	Given each vertex an \textit{activation timer} of rate $1$ and a \textit{deactivation timer} of rate $\mu$.
	The active set has the following dynamics.
	\begin{itemize}[noitemsep]
		\item 
		When the activation timer rings,
			activate the vertex if it is currently bootstrap-susceptible.
		
		\item 
		When the deactivation timer rings,
			deactivate the vertex.
	\end{itemize}
	Naturally, no action is taken if an already-(de)activated vertex is (de)activated.
\end{introdefn*}

The ``non-/active'' terminology is standard in the bootstrap literature.
The continuous-time nature of the process puts our variation in a similar realm to the \textit{contact process}.
Indeed, the evolution of the usual contact process is the same except that a vertex needs only to have a single active neighbour in order to be susceptible.
Our process can be seen as a ``two-choice''~contact~process.

\begin{introdefn*}[Two-Choice Contact Process]
	Let $\dd \in \mbn$; the ambient space is $\mbz^\dd$.
	Let $\mu \in (0, \infty)$.
	Initialise the infected set arbitrarily in $\mbz^\dd$.
	Give each vertex an \textit{infection timer} of rate $1$ and a \textit{recovery timer} of rate $\mu$.
	The infected set has the following dynamics.
	\begin{itemize}[noitemsep]
		\item 
		When the infection timer rings,
			choose two distinct $\ell_1$-neighbours uniformly at random and infect the vertex if and only if both neighbours are infected.
		
		\item 
		When the recovery timer rings,
			recover the vertex, removing the infection from it.
	\end{itemize}
\end{introdefn*}

Our process can also be seen as ``fact-checking'' rumour spread.

\begin{introdefn*}[Fact-Checking Rumour-Spreading Process]
	Let $\dd \in \mbn$; the ambient space is $\mbz^\dd$.
	Let $\mu \in (0, \infty)$.
	Initialise the rumour set arbitrarily in $\mbz^\dd$.
	Give each vertex a \textit{receive timer} of rate $1$ and a \textit{reset timer} of rate $\mu$.
	The rumour set has the following dynamics.
	\begin{itemize}[noitemsep]
		\item 
		When the receive timer rings,
			choose an $\ell_1$-neighbour uniformly at random.
		If that neighbour believes the rumour,
			then choose a distinct $\ell_1$-neighbour uniformly at random to confirm the rumour:
				the original vertex updates its opinion to believe the rumour if and only if the second neighbour also believes the rumour.
		
		\item 
		When the reset timer rings,
			the vertex resets its opinion to the default, non-rumour opinion.
	\end{itemize}
\end{introdefn*}

These last two processes are identical.
They are equivalent to the bootstrap process with recovery up to the adjustment of some rates by constant factors:
	susceptible vertices are added to the active set at rate $1$ in the bootstrap process,
	whilst their rate is the proportion of pairs of $\ell_1$-neighbours which are both infected in the contact and rumour-spreading processes.
These differ by at most $\binom{2\dd}2 \le 2\dd^2$.
Thus, one stochastically dominates the other up to changing the infection~rate:%
\[
	\operatorname{BootstrapWithRecovery}(\tfrac12 \dd^{-2}, \, \mu)
\lesssim
	\operatorname{TwoChoiceContact}(1, \, \mu)
\lesssim
	\operatorname{BootstrapWithRecovery}(1, \, \mu).
\]
Here, the parametrisation $(\lambda, \mu)$ indicates an infection rate $\lambda$ and recovery rate $\mu$.

Our set-up is to study local survival of the process when we fix $\dd$ and take $\mu$ small---thus, the result applies for all three models.
We tend to use the terminology of ``infection'' and ``recovery''.

The fact-checking rumour-spreading process was our initial motivation for studying this process.
In particular, we were interested in whether requiring each vertex to check the rumour with a second random neighbour before accepting it gives rise to a different behaviour from standard rumour spreading, where a single informed neighbour suffices.
This may indeed be the case in dimension $\dd = 2$: our proof of local survival there requires $\mu$ to be small in terms of $\pp$.
Should the converse also hold---ie, local survival fail when $\pp$ is small enough in terms of $\mu$---then a rumour started from a low enough density of informed vertices would be contained by this simple double-checking rule.

We realise the process via the standard graphical construction: independently at each vertex in $\mbz^\dd$, a $\Bern(\pp)$ initial mark and independent rate-$1$ and rate-$\mu$ Poisson clocks, for activation and deactivation.
As the flip rate is bounded by $1 + \mu$ and the update rule of finite range, these drive a unique non-explosive process, a measurable function of the marks and clocks \cite{L:ips, H:graphical}.
% Activation is monotone in the configuration and recovery is autonomous, so a single clock field couples all initial configurations monotonically---the coupling behind the restriction and domination arguments below.
The product structure makes events on disjoint space--time regions independent, and the driving measure is invariant and ergodic under the spatial shifts $\theta_\zz$ ($\zz \in \mbz^\dd$), with the process $\theta$-equivariant.

\subsection{Main Theorem: Local Survival}
\label{sec:intro:main}

We study the local survival of the bootstrap percolation process with recovery.

\begin{introdefn}[Local Survival]
\label{def:intro:main:local-survival}
	Let $\dd \in \mbn$.
	Let $(\XX_\tt)_{\tt\ge0}$ be a particle system on $\mbz^\dd$:
		$\XX_\tt \subseteq \mbz^\dd$ for all $\tt \ge 0$, with $\xx \in \XX_\tt$ indicating that there is a particle at $\xx \in \mbz^\dd$ at time $\tt$.
	There is \textit{local survival} if
	\[
		\brb{ \tt \ge 0 \midb \xx \in \XX_\tt }
	\quad
		\text{is unbounded}
	\Qforall
		\xx \in \mbz^\dd.
	\]
\end{introdefn}

\begin{introthm}[Local Survival]
\label{res:intro:main:local-survival}
	Let $\dd \in \mbn$ with $\dd \ge 2$.
	Let $\pp > 0$ and initialise $\Bern(\pp)^{\mbz^\dd}$, ie independent $\pp$-percolation.
	Let $\mu > 0$.
	Then, there is local survival almost surely in the following~cases.
	\begin{itemize}[noitemsep, leftmargin = 5em]
		\item [$\dd = 2$:]
		if $\mu$ is sufficiently small, as a function of $\pp$.
		
		\item [$\dd \ge 3$:]
		if $\mu$ is sufficiently small, uniformly in $\pp$ and independent of $\dd$.
	\end{itemize}
\end{introthm}

It is well-known that the process takes over the entire lattice without recovery---ie, $\mu = 0$---regardless of the initial density $\pp > 0$.
Our theorem shows that this still holds when the recovery rate $\mu$ is smaller than some absolute constant in dimension $\dd \ge 3$, but that this only partially extends to $\dd = 2$:
    there is local survival if $\mu > 0$ is small enough with respect to $\pp > 0$,
but
    there is local extinction if $\mu > 0$ is fixed first and $\pp > 0$ chosen sufficiently small.

The $\dd = 2$ results appear in the literature:
    independently and contemporaneously to our proof, \textcite{HT:kcm-out-of-equilibrium} established the local survival via the machinery of kinetically constrained models out of equilibrium;
    \textcite{C:two-choice-d2} established the local extinction in '92.

\subsection{Related Work}
\label{sec:intro:history}

Bootstrap percolation has an extensive literature.
The behaviour in dimension $\dd = 1$ is fairly trivial.
We thus restrict our attention to $\dd \ge 2$ throughout this discussion---and the rest of the paper.

Arguably, the most important result is showing that site percolation is `supercritical' for any density:
	let $\XX_0$ denote the initial configuration and $\XX_\infty$ the final bootstrap configuration;
	then,
	\[
		\pr{ \XX_\infty = \mbz^\dd } = 1
	\Qwhen
		\XX_0 \sim \Bern(\pp)^{\mbz^\dd}
	\Qforall
		\pp \in (0, 1].
	\]
This was proved by \textcite{E:bootstrap-supercritical-2d} for dimension $\dd = 2$ and by \textcite{S:bootstrap-supercritical-alld} for all $\dd \ge 3$.
In fact, \textcite{S:bootstrap-supercritical-alld} proved a more general result in which susceptibility requires $\ell \in [2, \dd]$ active neighbours.
The case $\ell > \dd$ trivially does not expand well as a single empty cubic region cannot be filled.
In the finite setting, if $\Lambda_\LL^\dd \subseteq \mbz^\dd$ denotes a regular box of $\LL_\infty$-width $\LL$, then
\[
	\pr{ \XX_\infty = \Lambda_\LL^\dd } \to 1
\Qas
	\toinf \LL
\Qwhen
	\XX_0 \sim \Bern(\pp)^{\Lambda_\LL^\dd}
\Quad{for all fixed}
	\pp \in (0, 1].
\]
This naturally begs the question,
	``What is the threshold for successful expansion in $\pp$ in terms of $\LL$?''
\textcite{AL:bootstrap-perc} show that the threshold is $\pp \asymp (\log \LL)^{-(\dd-1)}$:
%\textcite{AL:bootstrap-perc} show that the threshold is $\pp \asymp 1/\log \LL$:
\[
	\pr{ \XX_\infty = \Lambda_\LL^\dd } &\to 0
\Qif
	\XX_0 \sim \Bern\rbb{ (\lambda / \log \LL)^{\dd-1} }^{\Lambda_\LL^\dd}
\Qwith
	\lambda \in (0, \infty) \ \text{sufficiently small};
\\
	\pr{ \XX_\infty = \Lambda_\LL^\dd } &\to \mathrlap{1}\phantom{0}
\Qif
	\XX_0 \sim \Bern\rbb{ (\lambda / \log \LL)^{\dd-1} }^{\Lambda_\LL^\dd}
\Qwith
	\lambda \in (0, \infty) \ \text{sufficiently large}.
\]
\textcite{CM:bootstrap-perc} determined the threshold in the $\ell$-neighbours version, with $\ell \in [2, \dd]$.
%The case $\ell > \dd$ trivially does not expand well as a single empty cubic region precludes the complete filling of $\Lambda_\LL^\dd$.
%We only discuss $\ell = 2$ herein.

The next quest is to show that there is a sharp threshold and, provided there is, identify the constant.
\textcite{BB:sharp-bootstrap} established the sharpness of the threshold for any dimension $\dd \ge 2$.
\textcite{H:bootstrap-meta-2d} determined the constant in $\pp \asymp 1/\log \LL$ for $\dd = 2$---namely, $\pi^2/18$.
He also determined the time it takes for the origin to get infected in the limit $\pp \to 0$.
Balogh, Bollobás, Duminil-Copin and Morris~\cite{BBM:bootstrap-3d,BBDcM:boostrap-alld} subsequently determined a semi-explicit form for the constant for all dimensions $\dd \ge 2$ and all numbers $\ell \in [2, \dd]$ of neighbours.
%\textcite{BBM:boostrap-highd} also investigated similar questions on high-degree tori, where the dimension diverges too.
Many more references and discussions and be found in the introductions of the aforementioned papers; see, in particular, \cite{BBDcM:boostrap-alld}, from which we paraphrase the following paragraph.

The bootstrap process has also been studied on several other graphs, such as
	high-dimensional tori \cite{BB:bootstrap-hypercube,BBM:bootstrap-hypercube,BBM:boostrap-highd},
	infinite trees \cite{BPP:bootstrap-trees,BS:bootstrap-trees,FS:bootstrap-trees},
	the random regular graph \cite{BP:bootstrap-rand-reg,J:bootstrap-rand-reg},
	`locally tree-like' regular graphs \cite{BBM:bootstrap-hypercube}
and
	the Erd\H{o}s--Rényi random graph \cite{JLTV:bootstrap-er}.
Some of the techniques from these papers have been used to prove results about
	the low- or zero-temperature Glauber dynamics of the Ising model \cite{CM:low-temp-ising,FSS:zero-temp-ising,M:zero-temp-Ising}.

\subsection{Outline}
\label{sec:intro:outline}

We briefly overview the standard approach for showing that bootstrap percolation expands to fill the entire lattice.
We then explain where that approach fails once recovery is introduced.

Suppose that we can find an $\LL \times \LL$ box in which all vertices are active.
Now, suppose that there is an active vertex adjacent to each of the four boundary sides of the box.
These active vertices activate all the other vertices adjacent to the box.
This leads to a fully active $(\LL+2) \times (\LL+2)$ box.
Thus, it suffices to find such active vertices iteratively.
The probability of failing to find such an active vertex is $(1 - \pp)^\LL$, where $\pp$ is the underlying density.
This is summable over $\LL$ for all $\pp > 0$.
Ergodicity and translational invariance along with a Borel--Cantelli lemma complete the proof.

Very briefly, in the case of bootstrap percolation in a finite box of length $\nn$, one searches for a ``critical droplet'':
	a sub-box of length order $\LL \cq \log \nn$ which internally expands.
This `seed' is then used to spread the infection to the rest of the box.
This, combined with the previous paragraph, suggests a threshold at $\pp \asymp 1/\LL = 1/\log \nn$, since then $(1 - \pp)^\LL \asymp 1$.

We now explain where this goes wrong once recovery is introduced.
It is reasonable to assume that a large, fully-infected box remains `almost full', in some sense, for a long time if the recovery rate is small. Indeed, we show that the survival time is $\exp{ \LL^{\dd-1-\oh1} }$ for a box of length $\LL$ in dimension $\dd \ge 2$.
However, it takes time for the process to spread. It is not enough to say that
	there was an infected vertex along this face in the initial seed.
The infection needs to be there when the large box spreads to it.
Large boxes have some reinforcing structure, preserving the infection.
The individual pieces which are added to the boundary do not have this, so may well die out.

We counteract this by searching along the boundary of the current $\nn$-box for small $\LL$-boxes which survive sufficiently well.
These $\LL$-boxes have abnormally-infected initial seed, allowing their infection to persist long enough for the spreading infection to reach it before it dies out.
They are then used to spread the infection across the face of the box, analogously to in the no-recovery case.

These `persistent sub-boxes' correspond to an $\LL$-box in which the initial seed internally expands to fill the $\LL$-box in a bootstrap sense.
This ends up being exponentially unlikely, so we take $\LL \asymp \log \nn$ to guarantee their existence on the face.
This ``searching for logarithmically-small, abnormally-infected sub-boxes on the faces'' leads itself very naturally to a multi-scale~analysis.

Our multi-scale argument is a bit subtle and somewhat non-standard.
First, space--time boxes only control the evolution of the process in time, regardless of the initial configuration.
Second, the spread of information obtained from one good box at scale $\kk$ to a neighbouring box at scale $\kk$ proceeds via a delicate spreading process that uses boxes of scale much smaller than $\kk$.

We outline this multi-scale analysis approach in the next section.
It is applied in the section after, which also includes an outline of the application.

\section{Multi-Scale Analysis}
\label{sec:msa}

\subsection{Outline}
\label{sec:msa:outline}

%We now, very briefly, discuss the multi-scale analysis.
%The complete analysis is given in \S\ref{sec:msa} and is applied in \S\ref{sec:sur}.
%We give a fairly detailed outline of how the multi-scale analysis is used in \S\ref{sec:sur:outline}.
The primary purpose of the multi-scale analysis is to determine how long a `well-infected box remains infected'.
We describe how our multi-scale approach differs from the usual; this outline may not be as clear to those unfamiliar with many of the usual methods used in multi-scale analysis.

We define boxes and the renormalised lattice in the usual way.
We do not need to overlap the boxes spatially and the \emph{recovery} is autonomous, so is not able to `spread' from one box to another.
This means that \textit{good} internal evolution of a box is independent across distinct boxes.
Usually, mild correlations need to be handled, giving rise to a bound of the form
	``independent plus error''.

We hinted at the unusual nature of our multi-scale analysis in the previous paragraph: good \emph{internal evolution}.
Typically, a box is \textit{good} if it spreads infection to its neighbours in some sense.
If a percolating structure of good boxes can be found, then the infection is spread arbitrarily far, giving rise to survival.
Ours is not set up in this manner: \textit{good} refers only to the internal evolution.
%In particular, a box which is completely empty of infection initially and never receives any infection in the relevant time-interval can still be \textit{good}.

We additionally introduce the concept of \textit{almost full} configurations; this is also a multi-scale definition using renormalised lattices.
Boxes which have good evolution and are initially almost full spread infection. They do so in a bootstrap-like manner:
	if a box has good evolution and is adjacent to two boxes which have good evolution and are initially almost full, then the first box becomes almost full.
This separation of the definition of \textit{good} from the initial configuration is fundamental to our analysis; to the best of our knowledge, it is novel.

We said in the earlier outline that we search for `abnormally-infected sub-boxes'.
The fundamental building block in the definition of \textit{abnormally infected} is just a diagonal of infection from one corner to an opposite one. This is enough for the usual bootstrap process without recovery to internally expand.
However, we need some `robustness' to make sure that the initial configuration is not broken up by the recovery before it is able to expand.
To this end, we add some width to the diagonal, but also set it up as a multi-scale definition:
	each sub-scale must also give rise to a widened diagonal in the renormalised lattice.

\subsection{Boxes: Generic and Scale-Specific}
\label{sec:msa:boxes}

This section starts by introducing the precise concept of \textit{boxes}, which are used throughout the multi-scale analysis.
They are introduced first in a generic sense, then at different \textit{scales}.

%We define generic \textit{boxes} in this subsection.
%They have spatial index $\ii \in \mbz^\dd$ and are subsets of $\mbz^\dd$.

\begin{defn}[Generic Boxes]
\label{def:msa:boxes:single-scale}
Fix
	a spatial index $\ii \in \mbz^\dd$,
	a spatial length $\LL \in \mbn$,
	a temporal index $\SS \in \mbr_+$
and
	a temporal length $\TT \in \mbr_+$.
%We assume that all spatial lengths below are integers.
%
Define the \textit{box}
\[
	\bx(\ii; \LL, \SS, \TT)
\cq
	\rbb{ \LL \cdot \ii + \coi{ - \tfrac12 \LL, \tfrac12 \LL }^\dd }
\times
	\coi{ \SS, \SS + \TT }
\subseteq
	\mbz^\dd \times \mbn.
\]
We are often only interested in the spatial component:
write
\[
	\bbx(\ii; \LL)
\cq
	\LL \cdot \ii + \coi{ - \tfrac12 \LL, \tfrac12 \LL }^\dd.
\]
The boxes are ``closed on the left and open on the right''.
They thus form a (disjoint) partition~of~$\mbz^\dd$.

%If we desire just the spatial component of the box, then we indicate this by adding a bar, writing $\bbx(\ii; \LL)$, dropping the $(\SS, \TT)$ from the notation since it does not affect the spatial component.

Two spatial indices $\ii, \jj \in \mbz^\dd$ are \textit{perpendicularly adjacent} if $\dist_1(\ii, \jj) = 1$:
	they agree in all coordinates bar one in which they differ by $1$.
They are \textit{diagonally adjacent} if $\dist_1(\ii, \jj) = 2$ and $\dist_\infty(\ii, \jj) = 1$:
	they agree in all coordinates bar two in which they differ by $1$.
\end{defn}

We use the generic boxes above to iteratively define boxes at different \textit{scales} next.

\begin{defn}[\Scale\kk Boxes]
\label{def:msa:boxes:multi-scale}
Let
	$(\LL_\kk)_\kkinn \in \mbn^\mbn$ be a sequence of spatial lengths
and
	$(\TT_\kk)_\kkinn \in \mbr_+^\mbn$ be a sequence of temporal lengths.
Fix
	a spatial index $\ii \in \mbz^\dd$
and
	a temporal index $\SS \in \mbr_+$.
Scales are denoted by integers $\kk \in \mbn = \bra{0, 1, 2, ...}$.
Let $\kk \in \mbn$ be a scale.

A \textit{\scale\kk} box has spatial length $\LL_\kk$ and temporal length $\TT_\kk$:
\[
	\bx_\kk(\ii; \SS)
\cq
	\bx(\ii; \LL_\kk, \SS, \TT_\kk).
%\Qfor
%	\ii \in \mbz^\dd.
\]
The temporal index $\SS \in \mbr_+$ allows for translation in time.
Similarly,
define
\[
	\bbx_\kk(\ii)
\cq
	\bbx(\ii; \LL_\kk).
\]
\end{defn}

\begin{rmkt}[Integer Assumptions]
We assume implicitly throughout the paper that certain lengths are integers. Eg, we look at spatial lengths such as $\tfrac12 \LL$ and $\LL_\kk / \LL_{\kk-1}$ and temporal lengths such as $\TT_\kk / \TT_{\kk-1}$; we implicitly assume that the parameters are chosen so that these are all integers and that the sub-boxes tessellate each box exactly.
\end{rmkt}

Our multi-scale definitions involve repeatedly \textit{renormalising} the lattice at each sub-scale.

\begin{defn}[Renormalised Lattice]
\label{def:msa:boxes:renormalised}
A \scale\kk box is tessellated, both in space and in time, by disjoint \scale*{\kk-1} sub-boxes:
\[
	\bx_\kk(\ii; \SS)
=
	\cup_{(\jj, \mm) \in \bbx(\ii; \LL_\kk / \LL_{\kk-1}) \times [\TT_\kk / \TT_{\kk-1}]}
	\bx(\jj; \LL_{\kk-1}, \SS + (\mm-1) \TT_{\kk-1}, \TT_{\kk-1}).
\]
We often assign indicator variables to the tessellating sub-boxes, according to some rule. This gives a configuration in $\bbx(\ii; \LL_\kk / \LL_{\kk-1}) \times [\TT_\kk / \TT_{\kk-1}]$. We refer to this as the \textit{renormalised lattice}.
We often look only at the spatial component, giving a configuration in a box of spatial length~$\LL_\kk / \LL_{\kk-1}$.
\end{defn}

There are certain conditions that we require our scale parameters to satisfy.
The precise nature is primarily technical, required for our proof to work; the reader should not get hung up on the precise details.
%, but rather focus on the broad relative orders.
We collect all these in advance and introduce convenient shorthand.

\begin{con}[Scale Parameter Conditions]
\label{con:msa:scale-params}
	Suppose that the sequences
		$\SEQ*{\AA_\kk, \LL_\kk, \TT_\kk} \in \mbn^{\mbn}$
	and
		$\SEQ\BB \in \mbr^{\mbn}$
	satisfy $\AA_0 = 0$ and the following conditions for all $\kk \in \mbn_{\ge1}$:
	\begin{itemize}
		\item 
		\(
			\LL_\kk = \LL_{\kk-1}^{\BB_\kk};
		\)
		
		\item 
		\(
			1 < \BB_\kk, \BB_{\kk+1} \le \tfrac12 \AA_\kk
		\Qand
			8 \le \AA_\kk \le \tfrac13 (\LL_\kk / \LL_{\kk-1})^{\dd-1};
		\)
		
		\item 
		\(
			10 (\LL_\kk / \LL_{\kk-1})^{2\dd} \le \TT_\kk / \TT_{\kk-1} \le \LL_\kk^{4\dd};
		\)
		
%		\item 
%		$\AA_0 = 0$.
	\end{itemize}
	These are the basic conditions which we always assume that the scale parameters satisfy.
	
	We are fundamentally interested in only two cases for $\SEQ\AA$ as a function of $\SEQ\LL$:
	\[
		\AA_\kk
	\cq
		8
	\Qand
		\AA_\kk
	\cq
		\tfrac13 (\LL_\kk / \LL_{\kk-1})^{\dd-1}
	\Qfor
		\kk \in \mbn_{\ge1}.
	\]
\end{con}

The parameters $\SEQ\AA$ are used in the definition of \textit{good evolution}. In essence, they quantify how much `badness' is allowed to occur at lower scales.
In particular, the renormalised lattice $\bbx(\ii'; \LL_\kk / \LL_{\kk-1})$ requires at least $(\LL_\kk / \LL_{\kk-1})^{\dd-1}$ boxes to be empty, ie be given a $0$, in order for bootstrap expansion not to fill the entire box;
$\AA_\kk$ is chosen so that $2 \AA_\kk < (\LL_\kk / \LL_{\kk-1})^{\dd-1}$.

\subsection{Adjusted Bootstrap Percolation Process}
\label{sec:msa:adj-bootstrap}

\begin{figure}
	\centering
%\noindent%
\begin{minipage}{0.9\textwidth}
	\includegraphics[width=1\textwidth]{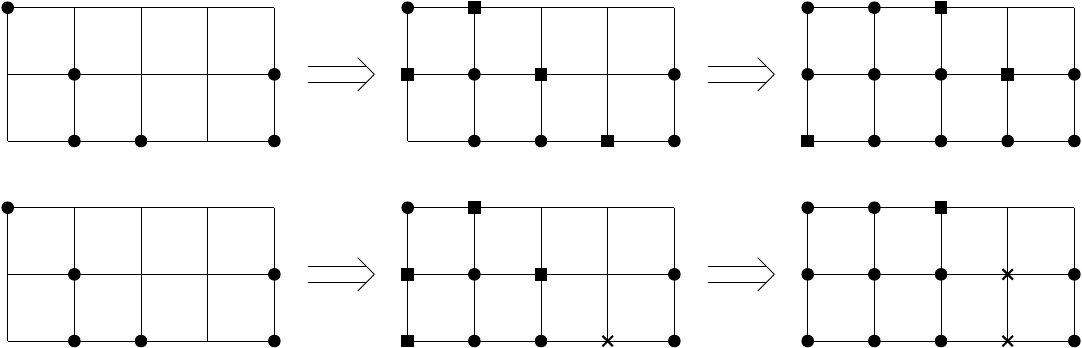}
	
	\caption{%
		The first row shows the evolution of the usual bootstrap process:
		\begin{itemize}[noitemsep, topsep = \smallskipamount]
			\item 
			filled circles $\bullet$ indicate vertices which are active at the beginning of the step;
			\item 
			all non-active vertices with at least two active $\ell_1$-neighbours are added in each step;
			\item 
			the adding of a site is indicated by a filled square $\blacksquare$.
		\end{itemize}
		The second row shows the evolution of the adjusted bootstrap process:
		\begin{itemize}[noitemsep, topsep = \smallskipamount]
			\item 
			additionally, the two active $\ell_1$-neighbours must be $\ell_\infty$-neighbours;
			\item 
			the vertices failing only this additional condition are indicated by a cross $\times$.
		\end{itemize}
		The first row continues growing until the entire rectangle is full;
		the second has stabilised
	}
	\label{fig:bootstrap_process}
\end{minipage}
%\vspace*{-3mm}
\end{figure}

We next introduce some material on bootstrap percolation.
For reasons which become apparent later, we use a slight adjustment to the usual bootstrap process.
Usually, given a current `active set' $\KK$, a single step involves adding all vertices which have at least two $\ell_1$-neighbours in $\KK$. In particular, if $\KK = \bra{ (0, 0), \: (2, 0) }$, then $(1, 0)$ is added as it has $(0, 0), (2, 0) \in \KK$ as neighbours---even though those two are not themselves diagonally adjacent.
We adjust the process by enforcing diagonal adjacency of the chosen neighbours.
In the example above, we need either $(1, 1)$ or $(1, -1)$ to be in $\KK$ additionally in order for $(1, 0)$ to be added.
See \cref{fig:bootstrap_process} for a visual comparison.

\begin{defn}[Adjusted Bootstrap Process]
\label{def:msa:adj-bootstrap:process}
Let $\Lambda \subseteq \mbz^\dd$.
%Suppress $\Lambda$ from the notation.
For $\KK \subseteq \Lambda$,
define
\begin{gather}
	\mcb_\Lambda(\KK)
\cq
	\KK
\cup
	\brb{ \ii \in \Lambda \setminus \KK \midb \exists \, \jj, \jj' \in \KK \st \dist_1(\ii, \jj) = \dist_1(\ii, \jj') = \dist_\infty(\jj, \jj') = 1 }.
\end{gather}
Use superscripts on $\mcb$ to denote iterates:
for $\KK \subseteq \Lambda$,
define
\[
	\mcb^0_\Lambda(\KK)
\cq
	\KK
\Qand
	\mcb^\nn_\Lambda(\KK)
\cq
	\mcb_\Lambda(\mcb^{\nn-1}_\Lambda(\KK))
\Qfor
	\nn \in \mbn.
\]
For $\XX_0 \subseteq \Lambda$,
define
\[
	\mcb^\infty_\Lambda(\XX_0)
\cq
	\LIM{\ninf}
	\mcb^\nn_\Lambda(\XX_0)
\Quad{and use the abbreviation}
	\XX_\infty
\cq
	\mcb^\infty_\Lambda(\XX_0).
\]
%Let $\XX_0 \subseteq \Lambda$.
%For $\nn \in \mbn$,
%define
%\[
%	\XX_\nn(X_0)
%\cq
%	\mcb^\nn_\Lambda\rbr{ \XX_0 };
%\Quad{set}
%	\XX_\infty
%=
%	\XX_\infty(X_0)
%\cq
%	\limt{\toinf \nn}
%	\XX_\nn(X_0)
%%\equiv
%%	\limt{\toinf \nn}
%%	\mcb^\nn_\Lambda(\XX_0)
%\eqqcolon
%	\mcb^\infty_\Lambda(\XX_0).
%\]
A \textit{step} involves adding all elements of $\Lambda$ which have at least two neighbours in the current set.

The sets $\rbr{\mcb^\nn_\Lambda(\XX_0)}_{\nn \in \mbn}$ are increasing \wrt inclusion in $\nn$, so $\XX_\infty = \mcb^\infty_\Lambda(\XX_0)$ is well-defined.
The \textit{bootstrap process} is $\rbr{\mcb^\nn_\Lambda(\XX_0)}_{\nn \in \mbn}$.
The final bootstrap configuration initialised at $\XX_0$ is $\XX_\infty$.
We emphasise that $\rbr{\mcb^\nn_\Lambda(\XX_0)}_{\nn \in \mbn}$, and in particular $\XX_\infty = \mcb^\infty_\Lambda(\XX_0)$, is a deterministic function of $\XX_0$.

We often associate a configuration $\YY \in \bra{0,1}^\Lambda$ with its indicator set
\(
	\bra{ \ii \in \Lambda \mid \YY(\ii) = 1 }
\subseteq
	\Lambda.
\)
\end{defn}

%It is actually more standard to use the $\ell_1$ neighbourhood, rather than the $\ell_\infty$ neighbourhood.
%The latter is needed for our purposes, but the analysis is not so different.

We are particularly interested in initial configurations of a box which \textit{bootstrap expand} to the full box:
	$X_0 \subseteq \Lambda$ such that $X_\infty = \Lambda$.
We call such initial configurations \textit{expandable}.
%see \cref{def:msa:good:def:expand}.

\begin{defn}[Expandable]
\label{def:msa:adj-bootstrap:expandable}
	Let $\Lambda \subseteq \mbz^\dd$ and $\AA \in \mbn$.
	The set of \textit{$\AA$-expandable} configurations is
	\[
		\expand[\Lambda][\AA]
	\cq
		\brb{ \XX \subseteq \Lambda \midb \mcb^\infty_\Lambda(\XX \setminus \RR) = \Lambda \ \text{for all} \ \RR \subseteq \Lambda \ \text{with} \ \abs \RR \le \AA }.
	\]
	In words, a configuration is \textit{$\AA$-expandable} if removing at most $\AA$ elements from it leaves a configuration which itself is still $0$-expandable.
%	We often drop $\Lambda$ from the notation when it is clear.
	We drop the ``$\AA$'' from the terminology when $\AA = 0$.
\end{defn}

%A configuration $\XX$ is \textit{$(\Lambda, \AA)$-expandable} if $\mcb^\infty_\Lambda(\XX \setminus \RR) = \Lambda$ for all $\RR \subseteq \Lambda$ with $\abs \RR \le \AA$.

We look at ever-larger boxes, so it does not make sense to require them to be \emph{completely} full: there is always going to be \emph{somewhere} without infection, \emph{sometime}, due to the autonomous healing.
Thus, we must allow some porosity in our definitions.
To this end, we introduce \textit{almost full} boxes.
%see \cref{def:msa:good:def:almost-full}.

\begin{defn}[Almost Full]
\label{def:msa:adj-bootstrap:almost-full}
	Let $\Lambda \subseteq \mbz^\dd$ and $\AA \in \mbn$.
	The set of \textit{$\AA$-almost full} configurations is
	\[
		\almost[\Lambda][\AA]
	\cq
		\brb{ X \subseteq \Lambda \midb \abs{\Lambda \setminus X} \le \AA }.
	\]
	In words, a configuration is \textit{$\AA$-almost full} if at most $\AA$ vertices are not included in it.
\end{defn}

We always look at boxes $\Lambda = \bbx(\ii; \NN)$,
	for some spatial index $\ii \in \mbz^\dd$ and spatial length $\NN \in \mbn$,
and consider $\AA \le \tfrac13 \NN^{\dd-1}$.
This way, ``almost full'' is stronger than ``expandable''.

\begin{lem}[Almost Full Implies Expandable]
\label{def:msa:adj-bootstrap:af-implies-expand}
	Let $\ii \in \mbz^\dd$ and $\NN \in \mbn$.
	Let $\Lambda = \bbx(\ii; \NN)$.
	Let $\AA, \AA' \in \mbn$ with $\AA, \AA' \le \tfrac13 \NN^{\dd-1}$.
	Then,
	\(
		\almost[\Lambda][\AA]
	\subseteq
		\expand[\Lambda][\AA']
	\);
	ie, an almost full configuration is expandable.
\end{lem}

\begin{Proof}
In order to make a configuration not expandable, an entire $(\dd-1)$-dimensional hyperplane must be removed. In a box of spatial length $\NN$, this requires removing $\NN^{\dd-1}$ sites.
Thus, at least $\NN^{\dd-1} - \AA \ge \AA'$ sites must be removed from an $\AA$-almost full box, so it is $\AA'$-expandable.
\end{Proof}

%We perform a multi-scale analysis.
These can be seen as \scale0 definitions. They are extended inductively to higher scales; see \cref{def:msa:good:def:expand,def:msa:good:def:almost-full}.
Informally, a configuration is expandable, respectively almost full, at a given scale if the configuration in the corresponding renormalised lattice is expandable, respectively almost full. This is made precise in the coming sections.

\subsection{Good Evolution and Its Consequences}
\label{sec:msa:good}

%We defined precisely what we meant by \textit{boxes} at different \textit{scales} in the previous section of preliminaries.
%It is in this section that we perform the multi-scale analysis.

Fundamental to our multi-scale analysis, and to almost every multi-scale analysis, is the appropriate definition of \textit{good} boxes and/or evolution.
Our process has many behaviours which typically occur and we want to exploit. But, it is a random process, so there is some probability that it does not behave as we expect.
\textit{Good evolution} will mean that the desired typical behaviours occur.

%Our definition of \textit{good evolution} for a box will be inductive:
%	a \scale\kk box will have \textit{good evolution} if not too many of its tessellating \scale*{\kk-1} boxes have \textit{bad evolution}, in a precise sense.
%Here, \textit{bad} means \textit{not good}; there is no intermediary option.
%\Scale0 \textit{goodness} will be defined by hand.

To this end, we define \textit{good evolution} in \S\ref{sec:msa:good:def}.
At the lowest scale, it has some basic properties that would be desired:
	no recovery locally;
	spread of information to neighbours;
	etc.
At higher scales, it simply says that not many of its sub-boxes in the renormalised lattice have bad evolution.

The definition and use of \textit{good} is one place in which our multi-scale analysis is somewhat non-standard:
	the definition of \textit{good} will be independent of the initial configuration.
There will be no guarantee that boxes with good evolution spread infection around, which is the standard multi-scale set-up. Eg, often, one looks for a percolating structure of good boxes which are used to spread information or infection arbitrarily far.
Rather, only boxes which also have a suitable initial configuration do so in our set-up---namely, those that are \emph{almost full}.
Boxes with good evolution then perform their own type of modified bootstrap process.
\begin{itemize}[noitemsep]
	\item 
	Boxes which are initially almost full and have good evolution expand in the bootstrap manner.
	
	\item 
	Those not initially almost full do not contribute to spreading even if they have good evolution.
	
	\item 
	Boxes without good evolution are not controlled; we may assume that they lose all infection.
\end{itemize}
This is the primary consequence of good evolution; it is made explicit in \cref{res:msa:good:cons:mod-be}.
Further consequences, including preservation of the almost full property, are exposited in \S\ref{sec:msa:good:cons}.

Finally, we estimate the probability that a box is good at different scales in \S\ref{sec:msa:good:prob}.

\subsubsection{Definitions}% of Good Evolution and of Expandable and Almost Full Configurations}
\label{sec:msa:good:def}

We first define what it means for a \scale0 box to have \textit{good evolution}.
This, crucially, does not depend on the initial configuration. It depends only on the evolution: infections and healings.

\begin{defn}[Good Evolution at \Scales0]
\label{def:msa:good:def:evo}
Fix
	a spatial index $\ii \in \mbz^\dd$,
	a spatial length $\LL \in \mbn$,
	a temporal index $\SS \in \mbr_+$
and
	a temporal length $\TT \in \mbr_+$.
Abbreviate $\bx \cq \bx(\ii; \LL, \SS, \TT)$ and $\bbx \cq \bbx(\ii; \LL)$.
Restrict infections to $\bbx$ during the interval $\coi{\SS, \SS + \tfrac12 \TT}$.%
	\footnote{``Restricted to $\bbx$'' means that we assume that all vertices outside $\bbx$, ie in $\bbx^c$, are uninfected. This stops any infection being passed from outside during $\coi{\SS, \SS + \tfrac12 \TT}$. This condition is not imposed during $\coi{\SS + \tfrac12 \TT, \SS + \TT}$}
Use the following notation.
\begin{itemize}
\item 
Define $\XX_0(\vv) \in \bra{0,1}$ to be the indicator that $\vv$ is occupied at time $\SS$ for $\vv \in \bbx$.

\item 
Let $\XX_\infty \in \bra{0,1}^{\bbx}$ denote the final bootstrap configuration initialised at $\XX_0$.

\item 
Let $\YY, \YY' \in \bra{0,1}^{\bbx}$ denote the configurations at times $\SS + \tfrac12 \TT$ and $\SS + \TT$, respectively.
\end{itemize}
Then,
the box $\bx = \bx(\ii; \LL, \SS, \TT)$ has \textit{good evolution} if the following conditions hold.
\begin{enumerate}%[label = \ensuremath{(\alph*)}]
\item \label{itm:msa:good:def:evo:recovery}
There are no recovery events in $\bx$,
	ie in $\bbx$ throughout the time-interval $\coi{\SS, \SS+\TT}$.

\item \label{itm:msa:good:def:evo:expand}
If $X_0 \in \expand[\bbx]$,
	ie ($0$-)expandable in the (adjusted) bootstrap percolation sense of \cref{def:msa:adj-bootstrap:expandable},
then the infection events in $\bx$ are such that
$\YY = \ONE^{\bbx}$,
	ie $\YY(\zz) = 1$ for all $\zz \in \bbx$.

\item \label{itm:msa:good:def:evo:spread}
For each pair $(\jj, \jj')$ of spatial indices which are each perpendicularly adjacent to $\ii$ and diagonally adjacent to each other,
if the vertices in $\bbx(\jj; \LL) \cup \bbx(\jj'; \LL)$ which are perpendicular neighbours to some vertex in $\bbx(\ii; \LL)$%
	\footnote{these are the two appropriate external faces of $\bbx(\ii; \LL)$}
are all infected throughout $\coi{\SS + \tfrac12 \TT, \SS + \TT}$,
then the infection events in $\bx$ are such that
$\YY' = \ONE^{\bbx}$.
	ie $\YY'(\zz) = 1$ for all $\zz \in \bbx$.%
	\footnote{In words, this says that the boxes with indices $\jj$ and $\jj'$ do a bootstrap step `infecting' $\ii$ if the appropriate faces of the two boxes are infected. All this needs is for the two appropriate internal faces of $\bbx(\ii; \LL)$ to be infected using the corresponding external faces. Then, the internal infections take over and spread the infection}
\end{enumerate}

This defines \textit{good evolution} at \scale0:
	a box $\bx_0(\ii; \SS) = \bx(\ii; \LL_0, \SS, \TT_0)$ has \textit{good evolution} if it has good evolution in the above sense.
We define \textit{good evolution} at higher scales inductively.
Let $\kk \in \mbn$.
A \scale\kk box has \textit{good evolution} if there are at most $\AA_\kk$ unoccupied sites in the renormalised lattice configuration indicating whether a \scale*{\kk-1} box has good evolution.
Unlike for \textit{expandable} and \textit{almost full}, this uses the full space--time renormalised lattice of \cref{def:msa:boxes:renormalised}: at most $\AA_\kk$ of all $(\LL_\kk / \LL_{\kk-1})^\dd \cdot \TT_\kk / \TT_{\kk-1}$ \scale*{\kk-1} sub-boxes, across all steps of the round, may have bad evolution.
%We define \textit{good evolution} at higher scales inductively.
%Let $\kk \in \mbn$.
%Suppose that we have defined \textit{good evolution} up to \scales{\kk-1}.
%A \scale\kk box is tessellated,
%	both in space and in time,
%by $(\LL_\kk / \LL_{\kk-1})^\dd \cdot (\TT_\kk / \TT_{\kk-1})$ \scale*{\kk-1} sub-boxes.
%It has \textit{good evolution at \scale\kk} if at most $\AA_\kk$ of its \scale*{\kk-1} tessellating sub-boxes do not have good evolution at \scale*{\kk-1}.
	%
\end{defn}

%An immediate consequence is that
\Scale0 boxes with good evolution perform their own type of bootstrap-spreading steps.
%, as explained now.
\begin{itemize}
	\item 
	Tessellate $\mbz^d \times [0, T]$ with boxes $\bra{ \bx(\ii; \LL, \TT) \mid \ii \in \mbz^\dd }$.
	Say that a spacial index $\ii \in \mbz^\dd$ is \textit{occupied at \scales0} if the configuration of $\bbx(\ii; \LL)$ is expandable, ie in $\expand*[\bbx(\ii; \LL)]$.
	
	\item 
	An unoccupied spacial index $\ii$ becomes occupied if it has two perpendicular neighbours which are diagonal neighbours of each other that are occupied \emph{if} all three boxes have good evolution.
	
	\item 
	If a box has bad evolution, then assume that it is unoccupied and has not spread any infection.
\end{itemize}

The above bootstrap step holds trivially at \scales0.
This is an immediate consequence of \cref{def:msa:good:def:evo}:
	they have no recoveries, by \cref{itm:msa:good:def:evo:recovery};
	they internally expand and spread infection, by \cref{itm:msa:good:def:evo:expand,itm:msa:good:def:evo:spread}, noting that $Y$ is the `half way' configuration in the notation there.

We want the same type of bootstrap spreading to hold at higher scales, too.
We cannot ask that arbitrarily large boxes are and remain completely full:
	there will be \emph{some} recovery at \emph{some} time.
Setting up and establishing this `spread' is one of the most important steps in the proof.

There are a couple of steps in this process.
We first show that certain initial configurations expand \emph{internally}, becoming `almost full', in a precise, multi-scale sense.
We then use these `almost-full' configurations to pass infection \emph{externally}, in a bootstrap-like manner.
This is all under the assumption that the boxes have good evolution. All bets are off, otherwise.

To this end, we define \emph{expandable} and \emph{almost full} precisely for different scales.

\begin{defn}[Expandable]
\label{def:msa:good:def:expand}
Recall the definition of \textit{$\AA$-expandable} from \cref{def:msa:adj-bootstrap:expandable}:
\[
	\expand[\Lambda][\AA]
\cq
	\brb{ \XX \subseteq \Lambda \midb \mcb^\infty_\Lambda(\XX \setminus \RR) = \Lambda \ \text{for all} \ \RR \subseteq \Lambda \ \text{with} \ \abs \RR \le \AA }
\Qfor
	\AA \in \mbn
\Qand
	\Lambda \subseteq \mbz^\dd.
\]
In words, even removing at most $\AA$ vertices, the bootstrap process expands to fill the entire set.

This defines \textit{expandable} at \scale0:
	a \scale0 configuration is \textit{expandable} if it is $0$-expandable.
(Recall that $\AA_0 = 0$.)
We define \textit{expandable} at higher scales inductively.
Let $\kk \in \mbn$.
A \scale\kk configuration is \textit{expandable} if the renormalised lattice configuration indicating whether a \scale*{\kk-1} configuration is expandable is itself $\AA_\kk$-expandable, in the \scale0 sense of \cref{def:msa:adj-bootstrap:expandable}.
\end{defn}

\begin{defn}[Almost Full]
\label{def:msa:good:def:almost-full}
	%
%Let $\Lambda \subseteq \mbz^\dd$.
%The set of \textit{$(\Lambda, \AA)$-almost full} configurations is
Recall the definition of \textit{$\AA$-almost full} from \cref{def:msa:adj-bootstrap:almost-full}:
\[
	\almost[\Lambda][\AA]
\cq
	\brb{ X \subseteq \Lambda \midb \abs{\Lambda \setminus X} \le \AA }
\Qfor
	\AA \in \mbn
\Qand
	\Lambda \subseteq \mbz^\dd.
\]
In words, a configuration is $\AA$-almost full if at most $\AA$ vertices are not included in it.

%We define \textit{almost full} at different scales analogously to \textit{expandable},
%replacing ``$\expand$'' with ``$\almost$''.

Let $\kk \in \mbn$.
A \scale\kk configuration is \textit{almost full} if the renormalised lattice configuration indicating whether a \scale*{\kk-1} configuration is almost full is itself $\AA_\kk$-almost full.
\end{defn}

%\begin{rmkt}[Dropping Scale-Quantifier]
%	Analogously to \cref{rmk:msa:good:def:drop-scale-quantifier}, we may drop the scale quantifier, saying phrases like, ``$\bbx_\kk(i)$ is almost full'' without adding ``\scales\kk''.
%\end{rmkt}

\begin{rmkt}[Dropping Scale-Quantifier]
	\label{rmk:msa:good:def:drop-scale-quantifier}
	When considering a \scale\kk box, we are only ever interested in whether it has good evolution at \scale\kk, not at \scale{\kk'} for some $\kk' \ne \kk$.
	We thus allow ourselves to drop the scale quantifier, simply saying, ``A \scale\kk box has good evolution'', dropping ``at \scale\kk''.
	We use the same abbreviation for ``almost full'' and ``expandable'', too.
\end{rmkt}

We know that ``almost full'' implies ``expandable'' at \scale0, by \cref{def:msa:adj-bootstrap:af-implies-expand}.
Our inductive definition means that the same holds at any scale whenever $\AA_\kk \le \tfrac13 (\LL_\kk / \LL_{\kk-1})^{\dd-1}$.

\begin{lem}[Almost-Full Implies Expandable]
\label{res:msa:good:def:almost-full-implies-expandable}
	Suppose that
%	$\SEQ\AA$ and $\SEQ\LL$ satisfy
	$\AA_\kk \le \tfrac13 (\LL_\kk / \LL_{\kk-1})^{\dd-1}$ for all $\kk \in \mbn$.
	Let $\kk \in \mbn$.
	If a \scale\kk configuration is almost full, then it is expandable.
\end{lem}

\begin{Proof}
By the inductive definition using the renormalised lattices, it is enough for an $\AA_\kk$-almost full \scale0 configuration to be $\AA_\kk$-expandable.
This is precisely what \cref{def:msa:adj-bootstrap:af-implies-expand} says.
\end{Proof}

%In order to make a configuration not expandable, an entire $(\dd-1)$-dimensional hyperplane must be removed. In a box of spatial length $\NN$, this requires removing $\NN^{\dd-1}$ sites. At \scale\kk, we look at the configuration of the \scale*{\kk-1} sub-boxes, so take $\NN \cq \LL_\kk / \LL_{\kk-1}$.
%But, $\AA_\kk \le \tfrac13 (\LL_\kk / \LL_{\kk-1})^{\dd-1} = \tfrac13 \NN^{\dd-1}$ for all $\kk \in \mbn$ always. So, removing $2 \AA_\kk < \NN^{\dd-1}$ sites leaves an expandable configuration.

%\begin{rmk}[Weakly and Strongly Expandable or Almost Full]
%\label{rmk:msa:good:def:weakly-strongly}
%	Recall from \cref{con:msa:scale-params} that we are fundamentally interested only in the cases
%	\[
%		\AA_\kk
%	\cq
%		8
%	\Qand
%		\AA_\kk
%	\cq
%		\tfrac13 (\LL_\kk / \LL_{\kk-1})^{\dd-1}
%	\Qfor
%		\kk \in \mbn_{\ge1}.
%	\]
%	We may add the qualifier \textit{weakly}, respectively \textit{strongly}, to \textit{expandable} in the former, respectively latter, case; add the qualifiers similarly, but in reverse, for \textit{almost full}.
%	In particular, strongly expandable/almost full implies weakly expandable/almost full.
%\end{rmk}

\subsubsection{Consequences}% of Good Evolution for Expandable and Almost Full Configurations}
\label{sec:msa:good:cons}

We now prove the aforementioned `modified bootstrap process' result.
This is really the most important result in the subsection, if not the whole proof.
We emphasise that the following result \emph{is not} probabilistic:
	it says that almost-full boxes perform a type of bootstrap-spreading deterministically under the assumption of good evolution.
We use induction on the scale.
%We combine all the claims together, so as to strengthen the inductive hypothesis.

\begin{prop}[Modified Bootstrap Process]
\label{res:msa:good:cons:mod-be}
	Assume that $\AA_\kk \le \tfrac13 (\LL_\kk / \LL_{\kk-1})^{\dd-1}$ for all $\kk \in \mbn$.
	Let $\kk \in \mbn$ and $\ii, \jj, \jj' \in \mbz^\dd$.
	Suppose that $\jj$ and $\jj'$ are each perpendicularly adjacent to $\ii$ and diagonally adjacent to each other.
	Suppose that each of the boxes $\bbx_\kk(\ii)$, $\bbx_\kk(\jj)$ and $\bbx_\kk(\jj')$ has good evolution at \scale\kk.
	Then, the following hold.
	
	\begin{enumerate}
		\item \label{itm:msa:good:cons:mod-be:expand}
		Suppose that $\bbx_\kk(\ii)$ is expandable initially, ie at time $0$.
		Then, $\bbx_\kk(\ii)$ is almost full at time~$\TT_\kk$.
		
		\item \label{itm:msa:good:cons:mod-be:spread}
		Suppose that $\bbx_\kk(\jj)$ and $\bbx_\kk(\jj')$ are both expandable initially.
		Then, $\bbx_\kk(\ii)$ is almost full at time $\TT_\kk$.
	\end{enumerate}
\end{prop}

\begin{Proof}
We prove this by induction on $\kk$.
It is true for $\kk = 0$ by the hands-on definition of good evolution at \scales0; recall \cref{def:msa:good:def:evo}.
Now assume that it has been proved up to \scales{\kk-1}.

The \scale*{\kk-1} sub-boxes tessellate the \scale\kk boxes in time, as well as in space:
	$\coi{ 0, \TT_\kk }$ is tessellated into $\cup_{\tt \in [\TT_\kk/\TT_{\kk-1}]} \coi{ (\tt-1) \TT_{\kk-1}, \tt \TT_{\kk-1} }$.
We call a sub-interval $\coi{ (\tt-1) \TT_{\kk-1}, \tt \TT_{\kk-1} }$ a \textit{\scale\kk step}; the \textit{\scale\kk round} $\coi{0, \TT_\kk}$ consists of $\TT_\kk / \TT_{\kk-1}$ \scale\kk steps.
When a \scale*{\kk-1} box has bad evolution, it is for one of these steps; it does not mean it has bad evolution in other steps too.

The sub-boxes with good evolution perform the desired bootstrap steps:
	both \cref{itm:msa:good:cons:mod-be:expand,itm:msa:good:cons:mod-be:spread} hold for \scales{\kk-1},
	by the inductive hypothesis.
The sub-boxes with bad evolution, on the other hand, may behave arbitrarily badly.
If $\bx_{\kk-1}(\ii'; (\tt-1) \TT_{\kk-1})$ has bad evolution,
then we assume that $\bbx_{\kk-1}(\ii')$ is empty of infection
%	ie every vertex is uninfected,
throughout the step.
%	ie the interval $\coi{ (\tt-1) \TT_{\kk-1}, \tt \TT_{\kk-1} }$.
Recovery cannot `spread' like infection can. This is an important point:
	a box can only stop being expandable if it is bad in some step.

Thus, the tessellating sub-boxes perform a type of \emph{modified bootstrap expansion}:
	the sub-boxes with good evolution perform bootstrap expansion,
	but those with bad evolution are set empty.
%This is all a consequence of the inductive hypothesis.

It thus suffices to prove the claim for $\kk = 0$ under slight modifications of the parameters:
	the box has spatial length $\LL \cq \LL_\kk / \LL_{\kk-1}$;
	a \emph{round} consists of $\TT \cq \TT_\kk / \TT_{\kk-1}$ \emph{steps}, each of which takes time $\TT_{\kk-1}$;
	the generic number $\AA \cq \AA_\kk$ is used in place of $\AA_0 = 0$.
%Here, $\LL_{-1} \cq 0 \eqqcolon \TT_{-1}$.
We abbreviate $\VV \cq \bbx(\ii; \LL)$.

To emphasise, we are considering the following process.
\begin{itemize}
	\item 
	The state is a configuration of $\VV$,
		ie an element of $\bra{0,1}^\VV$ or a subset of $\VV$.
	
	\item 
	In a single step,
		the vertices which have good evolution in that step perform a bootstrap-expansion step,
		whilst the vertices which are bad in that step are forced to be uninfected.
	
	\item 
	A total of $\TT$ steps are taken in the round.
	
	\item 
	Throughout the round,
		at most $\AA$ of the vertex--step pairs can be bad;
	that is, there are at most $\AA$ distinct pairs $(\vv, \tt) \in \VV \times [\TT]$ such that vertex $\vv$ is bad during step $\tt$.
\end{itemize}
We show \cref{itm:msa:good:cons:mod-be:expand,itm:msa:good:cons:mod-be:spread},
	ie internal expansion and external spread, respectively,
for this~process.

We also emphasise that `badness cannot spread':
	a vertex can only go from infected to uninfected in a given step if it itself was bad that step.
Thus, the number of infected vertices can only ever go down when a vertex--step pair is bad and can only even decrease by $1$ per bad vertex--step pair.

\smallskip

First, we establish a preliminary result on the number of non-infected vertices.
If a vertex--step pair is bad, then it can both stop the infected set from expanding in that step and remove one vertex from the infected set.
If all vertices are good in a given step and the configuration is not full, then at least one vertex is added to the infection set. This uses the fact that at most $\AA$ vertices are ever removed and the initial state is $\AA$-expandable, thus the state throughout is always \mbox{($0$-)expandable}.
This means that there is always at least one vertex which is susceptible to infection in the bootstrap sense.
%We say that a vertex is \textit{susceptible} to infection if a bootstrap step from,
%	ie applying $\mcb$ from \cref{def:msa:adj-bootstrap:process} to,
%the current configuration would cause it to be infected.
Thus, the size of the infected set increases by at least $\NN - 2 \AA$ in $\NN$ steps in which it is not fully infected. There are $\LL^\dd$ vertices, so there are at most $2 \AA + \LL^\dd \le 2 \LL^\dd-1$ steps in which the configuration is not fully infected.

We extend this to an interval in which the box is fully infected.
Even choosing these $2 \LL^\dd-1$ steps adversarially,
if $\TT$ steps are taken, then there must be a sub-interval of $\coi{0, \TT}$ of length at least $\floor{ \TT / (2 \LL^\dd) }$ throughout which the configuration is fully infected.
This result is an important one and we use it again later; we restate it in \cref{res:msa:good:cons:all-subbox:one-scale} below.

This easily extends to two boxes:
	there are at most $4 \LL^\dd-1$ steps in which both configurations are not fully infected simultaneously;
	so, again choosing these steps adversarially, there is a sub-interval of $\coi{0, \TT}$ of length at least $\floor{ \TT / (4 \LL^\dd) }$ throughout which both configurations are fully infected.
Here,
\(
	\TT = \TT_\kk / \TT_{\kk-1} \ge 10 (\LL_\kk / \LL_{\kk-1})^{2\dd} = 10 \LL^{2\dd},
\)
so there is an interval of length at least $2 \LL^\dd$.

\smallskip

We use this to establish \cref{itm:msa:good:cons:mod-be:expand}:
	internal expansion.
All vertices of $\VV$ are infected simultaneously in at most $2 \LL^\dd \le \TT$ steps, as above.
At most $\AA$ vertex--step pairs are bad, so the final number of uninfected vertices is at most $\AA$.
In other words, the final configuration is almost full.
%, as required.

%\smallskip

We turn to establishing \cref{itm:msa:good:cons:mod-be:spread}:
	external spread.
We now need the box $\VV$ above as well as two perpendicularly adjacent boxes $\UU$ and $\UU'$ which are mutually diagonally adjacent.
%Let $\FF$ and $\FF'$ denote the faces of $\UU$ and $\UU'$, respectively, which are (perpendicularly) adjacent to $\VV$.
There is an interval of length at least $2 \LL^\dd$ in which both $\UU$ and $\UU'$ are completely infected.
Forcing the faces of $\UU$ and $\UU'$ adjacent to $\VV$ to be infected makes $\VV$ expandable.
%Forcing these faces to be infected makes $\VV$ expandable.
This along with the good evolution of $\VV$ spreads the infection throughout $\VV$:
	it is fully infected in at most $2 \LL^\dd \le \TT$ steps.
It thus ends with at most $\AA$ uninfected, ie almost full.
%, as in the previous case.
	%
\end{Proof}

In the course of the above proof,
we established the following result on the number of non-infected vertices.
We had done a reduction to the case $\kk = 0$, with suitably adjusted parameters.
We restate that result here, as \cref{res:msa:good:cons:all-subbox:one-scale}, at a general scale, then deduce a simple corollary.
%Recall that we decompose the interval $\coi{0, \TT_\kk}$ into $\cup_{\tt \in [\TT_\kk/\TT_{\kk-1}]} \coi{(\tt-1) \TT_{\kk-1}, \tt \TT_{\kk-1}}$.

\begin{lem}[All Sub-Boxes Almost Full During Round]
\label{res:msa:good:cons:all-subbox:one-scale}
	Let $\kk \in \mbn$.
	Suppose that a \scale\kk box is both expandable and of good evolution.
	Then, there are at most $2 (\LL_\kk / \LL_{\kk-1})^\dd$ steps in the round of $\TT_\kk / \TT_{\kk-1}$ steps in which there is some \scale*{\kk-1} sub-box which is not both almost full and of good evolution.
	Moreover, there is an interval of length at least $\floor{ \tfrac12 (\TT_\kk / \TT_{\kk-1}) / (\LL_\kk / \LL_{\kk-1})^\dd }$ in which all \scale*{\kk-1} sub-boxes are both almost full and of good evolution.
\end{lem}

%Iterating this lemma shows that all vertices get infected at some point during the round.
Iterating this shows that boxes in all sub-scales become almost full at some point in the round.

\begin{cor}[All Sub-Boxes Almost Full During Round]
\label{res:msa:good:cons:all-subbox:all-scales}
	Let $\kk \in \mbn$.
	Suppose that a \scale\kk box is both expandable and of good evolution.
	Then, any sub-boxes of any sub-scale becomes almost full at some point in the round.
	In particular, every vertex gets infected at some point in the round.
\end{cor}

%\begin{cor}[All Vertices Infected During Round]
%\label{res:msa:good:cons:all-subbox:all-scales}
%	Let $\kk \in \mbn$.
%	Suppose that a \scale\kk box is both expandable and of good evolution.
%	Then, all (\scale0) vertices of this box are infected at some point throughout round
%	(but not necessarily simultaneously).
%\end{cor}

\begin{Proof}
This is a simple iteration of \cref{res:msa:good:cons:all-subbox:one-scale}.
For simplicity of notation, we take the \scale\kk box to be $\bx_\kk(0; 0)$ and show that an arbitrary vertex $\xx$ gets infected; for $\kk' < \kk$, write $\ii_{\kk'}$ for the index of the \scale*{\kk'} sub-box containing $\xx$.

%We start at \scales\kk.
Applying \cref{res:msa:good:cons:all-subbox:one-scale},
there exists $\mm_{\kk-1}$ such that
the \scale*{\kk-1} box $\bx_{\kk-1}\rbr{ \ii_{\kk-1}; \mm_{\kk-1} \TT_{\kk-1} }$ is both almost full and of good evolution.
Applying \cref{res:msa:good:cons:all-subbox:one-scale} again,
there exists $\mm_{\kk-2}$ such that
the \scale*{\kk-2} box $\bx_{\kk-2}\rbr{ \ii_{\kk-2}; \mm_{\kk-1} \TT_{\kk-1} + \mm_{\kk-2} \TT_{\kk-2} }$ is almost full and of good evolution.
Iterating this gives some time $\tt \in [\TT_\kk]$ such that
the \scale0 box $\bx_0(\ii_0; \tt)$ is almost full and of good evolution.
As $\AA_0 = 0$, this box is completely infected, so $\xx$ is infected at time $\tt$.
\end{Proof}

The majority of our statements regard almost-full or expandable configurations.
The reader should have in the back of their mind, however, that these can all be extended to include statements like ``all sub-boxes become almost full during the round'' by application of \cref{res:msa:good:cons:all-subbox:all-scales}.
%Indeed, we make this application explicit in the final subsection.

Back to the main \emph{modified bootstrap process} proposition,
an immediate corollary is that the almost-full property is preserved under good evolution.
We formalise this in the following statement.

\begin{cor}[Preservation of Almost Full Under Good Evolution]
\label{res:msa:good:cons:pres}
	Let $\kk \in \mbn$ and $\MM \in \mbn$.
	Suppose that the boxes $\bra{ \bx_\kk(0; (\mm-1) \TT_\kk) }_{\mm \in [\MM]}$ all have good evolution
	and the initial configuration of $\bbx_\kk(0)$ is expandable.
	Then, the configuration of $\bbx_\kk(0)$ is almost full at all times $\mm \TT_\kk$ with $\mm \in [\MM]$.
\end{cor}

\begin{Proof}
Any almost-full configuration is also expandable, by \cref{res:msa:good:def:almost-full-implies-expandable}.
So,
\cref{res:msa:good:cons:mod-be} says that $\bbx_\kk(0)$ goes from expandable to almost full in the first round and that the almost full property is preserved in subsequent rounds---%
whilst there is good evolution.
\end{Proof}

\cref{res:msa:good:cons:pres} says that if we start with an expandable configuration, then it is almost full at the end of each round, deterministically, so long as we have good evolution.
The probabilistic aspect comes into whether the box has good evolution or not.
The larger we can take $\AA_\kk$ to be, the more likely a box is to have good evolution; we always need $\AA_\kk \le \tfrac13 (\LL_\kk / \LL_{\kk-1})^{\dd-1}$, though.

We need to balance the desire for large $\AA_\kk$ with the initial configuration:
	ideally, we would take $\AA_\kk \cq \tfrac13 (\LL_\kk / \LL_{\kk-1})^{\dd-1}$;
	but we may need to take $\AA_\kk$ smaller, at least initially.
Indeed, having a larger $\AA_\kk$ makes it harder for the initial configuration to be expandable.
The rough idea for sparser initial configurations is to use a small value of $\AA_\kk$, eg order $1$, initially to increase the density of infection in the first round.
Once the density has increased, we replace $\AA_\kk$ with $\tfrac13 (\LL_\kk / \LL_{\kk-1})^{\dd-1}$.
Of course, we actually need to define this for all scales up to $\kk$, ie $\AA_\ell$ for $\ell \in [\kk]$, not just $\AA_\kk$.

\subsubsection{Probability}% of Having Good Evolution}
\label{sec:msa:good:prob}

We use a standard multi-scale analysis approach for estimating the probability that a box has good evolution.
Typically in multi-scale analyses, boxes are overlapping, which causes correlations, leading to a ``independent term plus error term'' approach.
This adds some additional technical challenge, controlling this error term, but it is usually relatively harmless.
Our boxes, on the other hand, are disjoint, so the events are independent across different boxes at a given scale and the ``error term'' does not exist.
Having the boxes disjoint is not so important; it just simplifies some calculations slightly.
What is crucial is separating the definition of \textit{good} from the initial configuration: this ensures that the \textit{good evolution} property is independent across time-slots.

We keep $\SEQ\AA$ general for now.
We apply the estimate below using different values of $\SEQ\AA$ according to the  case:
	larger when the initial configuration has a very large amount of infection;
	smaller when it has less.
Importantly, the property of \emph{good evolution} depends only on the \emph{evolution}, not the \emph{initial configuration}.
Recall that $\mu$ is the recovery rate of an infected vertex.

\begin{prop}[Probability of Good Evolution]
\label{res:msa:good:prob}
	Denote the probability that the \scale\kk box $\bx_\kk(0; 0)$ has bad evolution by $\rho_\kk$ for $\kk \in \mbn$.
	By translational invariance, this probability is the same for any \scale\kk box $\bx_\kk(\ii; \SS)$.
	Given any function $\ff : \mbn \to (0,1)$, there exist functions $\TT_\star^\pm : \mbn \to \mbr_+$ and $\mu_\star : \mbn^2 \to (0,1)$ such that
	for
		all $\LL_0 \in \mbn$,
		all $\TT_\star^- \le \TT_0 \le \TT_\star^+$,
		all $\mu \le \mu_\star(\LL_0, \TT_0)$
	and
		all $\kk \in \mbn$,
	\[
		\rho_0 \le f(\LL_0)
	\Qand
		\rho_k \le \rho_0^{ \PROD\AA / 2}.
	\]
\end{prop}

\begin{Proof}
Consider first \scales0.
Given any $\LL_0$, any $\TT_0$ and any function $\ff_0 : \mbn \to (0,1)$,
we can choose the recovery rate $\mu$ sufficiently small so that
there is no recovery before $\TT_0$ with probability at least $1 - \ff_0(\LL_0)$.
Given this, the expected time to infect the entirety of the \scale0 box from a given expandable configuration is at most $\LL_0^\dd$.
Indeed, at most $\LL_0^\dd$ steps are required and the time each step takes is stochastically dominated by the exponential-$1$ distribution.
Given any $\LL_0$ and any function $\ff_1 : \mbn \to (0,1)$,
we can choose the time $\TT_0$ so that
the entire box is infected from a given expandable configuration with probability at least $1 - \ff_1(\LL_0)$ conditional on no recovery.
There are at most $2^{\LL_0^\dd}$ expandable configurations.
So, the probability that they all expand to fill the entire box by $\TT_0$ is at least $1 - 2^{\LL_0^\dd} \ff_1(\LL_0)$, by the union bound, again conditional on no recovery.

We combine these into a single statement:
	the probability that all \scale0 events hold is at least%
	\[
		\rbb{ 1 - 2^{\LL_0^\dd} \ff_1(\LL_0) }
	\cdot
		\rbb{ 1 - \ff_0(\LL_0) }.
	\]
This is at least $1 - \ff(\LL_0)$ if
we set
\(
	\ff_0(\LL) \cq 2^{-1} \ff(\LL)
\Qand
	\ff_1(\LL) \cq 2^{-\LL^\dd-1} \ff(\LL)
\Qfor
	\LL \in \mbn.
\)

\smallskip

We now turn our attention to higher scales. We use an iterative proof.
Let $\kk \in \mbn$.
The events
\[
	\brb{ \bx_{\kk-1}(\ii;  (\mm -1) \TT_{\kk-1}) \ \text{has good evolution} }
\Qand
	\brb{ \bx_{\kk-1}(\ii'; (\mm'-1) \TT_{\kk-1}) \ \text{has good evolution} }
\]
are independent, unless $(\ii, \mm) = (\ii', \mm')$, as noted before.
A \scale\kk box is tessellated,
	in space and in time,
by $\NN_\kk \cq (\LL_\kk / \LL_{\kk-1})^\dd \cdot (\TT_\kk / \TT_{\kk-1})$ \scale*{\kk-1} sub-boxes.
Thus,
\[
	\rho_\kk
=
	\binomt{\NN_\kk}{\AA_\kk} \cdot \rho_{\kk-1}^{\AA_\kk}
\le
	\NN_\kk^{\AA_\kk} \rho_{\kk-1}^{\AA_\kk}
\le
	\LL_\kk^{5 \dd \AA_\kk} \rho_{\kk-1}^{\AA_\kk},
%\label{eq:msa:good:prob:k->k-1}
%\nt
\]
since $\NN_\kk = (\LL_\kk / \LL_{\kk-1})^\dd (\TT_\kk / \TT_{\kk-1})$ and, from \cref{con:msa:scale-params}, $\TT_\kk / \TT_{\kk-1} \le \LL_\kk^{4\dd}$.
Were the factor $\LL_\kk^{5 \dd \AA_\kk}$ not there, we would get simply $\rho_\kk \le \rho_0^{\PROD\AA}$.
We show that the existence of the factor $\LL_\kk^{5 \dd \AA_\kk}$ does not have too much impact, costing us only a factor $\tfrac12$ in the exponent.

We first write $\LL_\kk$ as
\(
	\LL_\kk
=
	\LL_{\kk-1}^{\BB_\kk}
=
	\cdots
=
	\LL_0^{\PROD\BB}.
\)
Plugging this in above and iterating gives
%\cref{eq:msa:good:prob:k->k-1} gives
\[
	\rho_\kk
&
\le
	\LL_0^{5 \dd \PROD*\BB \AA_\kk}
	\rho_{\kk-1}^{\AA_\kk}
\\&
\le
	\LL_0^{5 \dd \PROD*\BB \AA_\kk}
	\LL_0^{5 \dd \PROD*\BB[1][\kk-1] (\AA_\kk \AA_{\kk-1})}
	\rho_{\kk-2}^{\AA_\kk \AA_{\kk-1}}
%\\&
%\le
%	\LL_0^{5 \dd \PROD*\BB \AA_\kk}
%	\LL_0^{5 \dd \PROD*\BB[1][\kk-1] (\AA_\kk \AA_{\kk-1})}
%	\LL_0^{5 \dd \PROD*\BB[1][\kk-2] (\AA_\kk \AA_{\kk-1} \AA_{\kk-2})}
%	\rho_{\kk-3}^{\AA_\kk \AA_{\kk-1} \AA_{\kk-2}}
\\&
\le
	\expb{
		5 \dd \log \LL_0
	\cdot
		\sumt{\ell=0}[\kk-1]
		\PROD*\BB[1][\kk-\ell]
		\PROD*\AA[\kk][\kk-\ell]
	}
\cdot
	\rho_0^{\PROD\AA}
%\\&
%=
%	\expb{
%		5 \dd \log \LL_0
%	\cdot
%		\sumt{\ell=1}[\kk]
%		\PROD*\BB[1][\ell]
%		\PROD*\AA[\kk][\ell]
%	}
%\cdot
%	\rho_0^{\PROD\AA}
\\&=
	\expB{
		5 \dd \BB_1 \log \LL_0
	\cdot
		\PROD*\AA
	\cdot
		\sumt{\ell \in [\kk]}
		\tfrac
			{\PROD\BB[2][\ell]}
			{\PROD\AA[1][\ell-1]}
	}
\cdot
	\rho_0^{\PROD\AA}
\\&
\le
	\expb{ 10 \dd \BB_1 \log \LL_0 \cdot \PROD*\AA }
\cdot
	\rho_0^{\PROD\AA}
=
	\rbb{ \LL_0^{ 10 \dd \BB_1 } \rho_0 }^{\PROD\AA},
\]
using
	$\BB_{\ell+1} \le \tfrac12 \AA_\ell$ for all $\ell \ge 1$.
%	so the sum is at most $\sumt{\ell \ge 1} 2^{-(\ell-1)} = 2$.
Using the first part with $\ff(\LL) \cq \LL^{-20 \dd \BB_1}$,
we obtain
\[
	\rho_\kk
\le
	\rbb{ \LL_0^{ 10 \dd \BB_1 } \rho_0 }^{\PROD\AA}
\le
	\rho_0^{\PROD\AA/2}.
\qedhere
\]
\end{Proof}

\subsection{Long Survival from Expandable Configurations}
\label{sec:msa:long-surv}

We now combine
	the preservation of the almost-full property under good evolution (\cref{res:msa:good:cons:pres})
with
	the probability of having good evolution (\cref{res:msa:good:prob}).
Herein, \textit{almost full} means \wrt
\[
	\AA_\kk
\cq
	\tfrac13 (\LL_\kk / \LL_{\kk-1})^{\dd-1}
\Qforall
	\kk \in \mbn.%_{\ge1}
%\Qand
%	\AA_0
%\cq
%	0.
\]
Recall that always $\AA_0 = 0$.
\textit{Expandable} has two version \wrt which it refers:
\[
	\AA_\kk
\cq
\begin{cases}
	\tfrac13 (\LL_\kk / \LL_{\kk-1})^{\dd-1}
		&\text{for all}\quad \kk \in \mbn,
		\quad\textit{strongly expandable};
\\
	8,
		&\text{for all}\quad \kk \in \mbn,
		\quad\textit{weakly expandable}.
\end{cases}
\]
``Strongly expandable'' implies ``weakly expandable'', by assumption; ``almost full'' implies both.
%We recall that, by assumption,
%$8 \le \AA_\kk \le \tfrac13 (\LL_\kk / \LL_{\kk-1})^{\dd-1}$
%$\tfrac13 (\LL_\kk / \LL_{\kk-1})^{\dd-1} \ge 8$
%for all $\kk \in \mbn$. So, ``strongly expandable'' is indeed a stronger condition than ``weakly expandable''.
%Both are implied by ``almost full''.

The key idea is that a weakly expandable configuration becomes almost full, and thus strongly expandable, in one step under good evolution.
This is preserved by further steps under good evolution.
We are thus able to estimate the `survival time' of weakly-expandable configurations.

\begin{cor}[Long Survival from Weakly-Expandable Configurations]
\label{res:msa:long-surv}
	Let $\kk \in \mbn$ and $\ii \in \mbz^\dd$.
	Let $\MM_\kk \cq \exp{ 3^{-\kk} \LL_\kk^{\dd-1} }$.
	Suppose that the initial configuration of $\bbx_\kk(\ii)$ is weakly expandable.
	Then, the configuration of $\bbx_\kk(\ii)$ is almost full at all times $\mm \TT_\kk$ with $\mm \in [\MM_\kk]$ \whp.
\end{cor}

\begin{Proof}
The process is translation-invariant, so it suffices to prove the result for $\ii = 0$.

First, we let the weakly expandable configuration become almost full,
using \cref{res:msa:good:cons:mod-be}.
Subsequently, we keep the configuration almost full,
using \cref{res:msa:good:cons:pres}.
Each round $\coi{ (\mm-1) \TT_\kk, \mm \TT_\kk }$ requires the evolution to be good.
The probability of this is controlled by \cref{res:msa:good:prob}:
	each has failure probability at most $\rho_0^{\PROD\AA/2}$ and the event is independent over rounds.
Thus, the first step has good evolution \whp.
We now calculate the exponent:
\[
	\PROD\AA
=
	3^{-\kk}
	\prodt{\ell \in [\kk]}
	(\LL_\ell / \LL_{\ell-1})^{\dd-1}
=
	3^{-\kk} \LL_0^{-\dd+1} \cdot \LL_\kk^{\dd-1}.
\]
We may assume that $\rho_0 \le \exp{ - 4 \LL_0^{\dd-1} }$, by \cref{res:msa:good:prob}.
So, the failure probability satisfies%
\[
	\rho_0^{\PROD\AA / 2}
=
	\expb{ - 3^{-\kk} \LL_\kk^{\dd-1} \cdot \tfrac12 \log(1/\rho_0) / \LL_0^{\dd-1} }
\le
	1/\MM_\kk^2.
\]
Thus, the remaining steps all have good evolution \whp, by the union bound.
\end{Proof}

%We have now shown that expandable configurations survive for a long time---even only weakly expandable ones.

\begin{rmkt}[Tightness of Survival Time]
We have shown that an almost-full configuration of length $\LL$ `survives' for time $\exp{ \LL^{\dd-1-\oh1} }$.
This is actually tight, up to the $\oh1$ term:
	the survival time is at most $\exp{ \Oh{\LL^{\dd-1}} }$.
We briefly sketch the proof, using a simple two-dimensional example.
%The idea is to iteratively cut the square in half.

Suppose that the box $\coi{0, \LL} \times \coi{0, \LL}$ is initially fully infected.
There is a chance at least $e^{-\cc \LL}$ that a width-$2$ vertical strip in the centre fully recovers in a monotonic manner---with no interim reinfections---for some $\cc > 0$ which depends on the recovery rate $\mu$.
It thus takes time $e^{\cc \LL}$ for this to happen.
When it happens, then the infected set is split into two parts:
	$\coi{0, \tfrac12 \LL - 1} \times \coi{0, \LL}$ and $\coi{\tfrac12 \LL + 1, \LL} \times \coi{0, \LL}$.
These can never rejoin using only infections from within the box, due to the bootstrap nature of the infections.
%, and can thus be handled independently.

The two parts can subsequently be handled independently.
Take one of the two parts and split it in half horizontally, using the same monotonic splitting as above.
The horizontal length is only $\tfrac12 \LL$, so this takes time $e^{\cc \LL/2}$.
Doing this to both rectangles, we are left with four $\tfrac12 \LL$-squares.
%By induction, each takes time at most $\exp{\Th{\LL/2}}$.

Iterating this, we sum a geometric series $\exp{\cc \LL / 2^\jj}$ over $\jj \ge 0$, each term weighted by some polynomial in $\LL$. The sum converges and is dominated by its first term, $e^{\cc \LL}$, proving the claim.
\end{rmkt}

\subsection{Finding Weakly Expandable Configurations}
\label{sec:msa:find}

We have shown that expandable configurations survive for a long time:
	$\exp{\LL^{\dd-1-\oh1}}$, where $\LL$ is their spatial length.
The next step is to show how to find such configurations.
The underlying law is always given by an $\eps$-uniform distribution:
	$\Bern(\eps)^{\mbz^\dd}$.

We do this in two subtly, but importantly, different set-ups:
\begin{itemize}[noitemsep]
	\item 
	first,
	we fix a density $\eps > 0$ and consider an arbitrarily large length $\LL_0$;
	
	\item 
	second,
	we fix a length $\LL_0$ and consider an arbitrarily small density $\eps \in (0,1)$.
\end{itemize}
The first case, which is weaker, is used for finding expandable configurations in dimension $\dd = 2$; the second is used when $\dd \ge 3$.
The initial configuration is translation-invariant.
Thus, it suffices to look at boxes centred at the origin $0 \in \mbz^\dd$ when estimating probabilities of being expandable.
We drop this $0$ from the notation for simplicity, eg writing $\bbx(\LL)$ for $\bbx(0; \LL)$.

\subsubsection{Dimension $\dd = 2$: Arbitrarily Large Spatial Length}
\label{sec:msa:find:2}

We consider only dimension $\dd = 2$ in this part.
The arguments extend to higher dimensions, but we do not use them in such cases.
We restrict to $\dd = 2$ to ease the notation.

It is well known that bootstrap $\pp$-percolation expands \whp for any density $\pp \in (0,1)$ provided the size of the box is large enough.
%see \cref{res:msa:find:2:base-scale} below.
This means that we can make the process `supercritical' by taking $\LL_0$ sufficiently large in terms of $\eps$;
see \cref{res:msa:find:2:multi-scale} below.
However, recall that we also needed to take the recovery rate $\mu$ sufficiently small in terms of $\LL_0$ earlier to estimate the probability of good evolution in \cref{res:msa:good:prob}.
This is why our survival statement in \cref{res:intro:main:local-survival} for $\dd = 2$ requires $\mu$ to be sufficiently small in terms of $\eps$.
For $\dd \ge 3$, we search for expandable configurations in a different, somewhat more robust, manner---allowing $\eps$ to be chosen \emph{after} $\mu$.

We use the following shorthand for the probability of being $0$- or $8$-expandable.

\begin{nota}
	Let $\LL \in \mbn$ and $\qq \in (0,1)$.
	Abbreviate $\bbx \cq \bbx(\LL)$.
%	Let $\XX \sim \Bern(\qq^{400})^{\bbx}$ and $\YY \sim \Bern(\qq)^{\bbx}$.
%	Denote
	\begin{alignat*}{2}
		\PP(\LL, \qq)
	&\cq
		\pr{ \XX_\qq \in \expand[\bbx][0] }&&
	\Qwhere
		\XX_\qq \sim \Bern(\qq)^{\bbx};
	\\
		\QQ(\LL, \qq)
	&\cq
		\pr{ \YY_\qq \in \expand[\bbx][8] }&&
	\Qwhere
		\YY_\qq \sim \Bern(\qq)^{\bbx}
	\end{alignat*}
	In words, $\PP(\LL, \qq)$/$\QQ(\LL, \qq)$ is the probability that $\XX_\qq$/$\YY_\qq$ is $0$-/$8$-expandable, respectively.
	
	We also desire notation for multi-scale estimates:
		given $\eps \in (0,1)$ and $\kk \in \mbn$,
		let $\QQ_\kk(\eps)$ denote the probability that an $\eps$-uniform configuration in $\bbx_\kk$ is weakly expandable at \scales\kk.
	%\[
	%	\QQ_\kk(\eps)
	%\Quad{denote the probability that}
	%	\Bern(\eps)^{\bbx_\kk}
	%\Quad{is weakly expandable}
	%	\text{at scale $\kk$}.
	%\]
\end{nota}

%	\begin{itemize}
%		\item 
%		$\PP(\LL, \pp)$ is the probability that a configuration is $0$-expandable.
%		
%		\item 
%		$\QQ(\LL, \pp)$ is the probability that a configuration is $8$-expandable.
%	\end{itemize}

First, we estimate the probability of being $8$-expandable in terms of being $0$-expandable.

\begin{lem}
\label{res:msa:find:2:8-1}
	For all $\qq \in (0, 1)$,
	there exists a $\qq' \in (0, 1)$ such that,
	for all sufficiently large $\LL \in \mbn$,
%	we have
	\[
		\PP\rbr{\LL, \qq'}
	\le
		\QQ(\LL, \qq)
	\le
		\PP\rbr{\LL, \qq}.
	\]
\end{lem}

\begin{Proof}
Clearly, $8$-expandable implies $0$-expandable, so $\QQ(\LL, \qq) \le \PP(\LL, \qq)$.

Abbreviate $\bbx \cq \bbx(\LL)$.
We establish the other inequality by constructing $\ZZ$ with
\[
	\XX_{\qq'}
\sim
	\Bern\rbr{\qq'}^\bbx
\lesssim
	\ZZ
\lesssim
	\Bern(\qq)^\bbx
\sim
	\YY_\qq
\quad
	\text{pointwise}
\]
with the property that $\ZZ$ is $8$-expandable if and only if it is $0$-expandable.
Indeed, then
\[
	\PP\rbr{\LL, \qq'}
=
	\pr{ \XX_{\qq'} \in \expand[\bbx][0] }
\le
	\pr{ \ZZ \in \expand[\bbx][0] }
=
	\pr{ \ZZ \in \expand[\bbx][8] }
\le
	\pr{ \YY_\qq \in \expand[\bbx][8] }
=
	\QQ(\LL, \qq).
\]

Given $\XX_{\qq'} \sim \Bern(\qq')^\bbx$, define $\ZZ$ by filling in the entire $9$-neighbourhood of each of the occupied vertices in $\XX_{\qq'}$:
\[
	\ZZ(\ii)
\cq
	\oneb{ \exists \, \jj \in \nbhd_\infty^9(\ii) \cap \bbx : \XX_{\qq'}(\jj) = 1 }
\Qfor
	\ii \in \bbx.
\]
Clearly, $\ZZ \ge \XX_{\qq'}$ pointwise.

Consider a realisation of $\ZZ$ and remove at most $8$ vertices from a given $9$-neighbourhood which is fully occupied.
However these $8$ vertices are removed, all the remaining vertices in the neighbourhood are occupied, so the bootstrap process refills this entire $9$-neighbourhood---regardless of the configuration elsewhere in $\bbx$.
Thus, $\ZZ$ is $8$-expandable if and only if it is $0$-expandable.

It remains to prove the existence of $\qq' \in (0, 1)$ and $\YY_\qq \sim \Bern(\qq)^\bbx$ such that $\ZZ \le \YY_\qq$ pointwise.
The following hold, required for Liggett--Schonmann--Stacey (LSS) domination~\cite{LSS:domination}:
\begin{itemize}[noitemsep, topsep=\smallskipamount]
	\item 
	the dilation $\ZZ$ of $\XX_{\qq'}$ has finite-range dependence and finite dependency degree;

	\item 
	the marginal $\pr{ \ZZ(\ii) = 1 } \le \abs{\nbhd_\infty^9(0)} \qq' \le 400 \qq' \to 0$ as $\qq' \to 0$, by the union bound.
\end{itemize}
LSS then implies that $\ZZ$ is stochastically dominated by a product measure $\Bern(\rho(\qq'))^\bbx$ with $\rho(\qq') \to 0$ as $\qq' \to 0$.
The result follows by taking $\qq'$ sufficiently small so that $\rho(\qq') \le \qq$.
\end{Proof}

%In particular,
%\[
%	\PP\rbr{\LL, \qq^{400}}
%=
%%	\pr{ \XX \ \text{is $0$-expandable} }
%	\pr{ \XX \in \expand[\bbx][0] }
%&
%\le
%%	\pr{ \ZZ \ \text{is $0$-expandable} }
%	\pr{ \ZZ \in \expand[\bbx][0] }
%\\&
%=
%%	\pr{ \ZZ \ \text{is $8$-expandable} }
%	\pr{ \ZZ \in \expand[\bbx][8] }
%\le
%%	\pr{ \YY \ \text{is $8$-expandable} }
%	\pr{ \YY \in \expand[\bbx][8] }
%=
%	\QQ(\LL, \qq).
%\]

Given this estimate, it now suffices to lower bound the probability of being $0$-expandable.

\begin{lem}%[cf {\cite[Lemma~4.1]{CM:bootstrap-perc}}]
\label{res:msa:find:2:base-scale}
%	There exists a constant $\alpha > 0$ such that the following holds.
	Let $\LL \in \mbn$, $\pp \in (0,1)$ and $\XX_0 \sim \Bern(\pp)^{\bbx(\LL)}$.
	Then,
	\[
		\PP(\LL, \pp)
	\to
		1
	\Qas
		\LL \to \infty
	\Qforall
		\pp \in (0,1).
	\]
\end{lem}

\begin{Proof}
This statement is well known for the usual bootstrap process, with quantification of $\PP(\LL, \pp)$.
Our bootstrap process is adjusted slightly:
	a vertex is only susceptible if its two neighbouring active vertices are diagonally adjacent.
It is easy to see that this adjustment does not change the fact that $\PP(\LL, \pp) \to 1$, eg by using a stochastic domination in a similar way to in the previous proof.
\end{Proof}

%\begin{lem}[{\cite[Lemma~4.1]{CM:bootstrap-perc}}]
%\label{res:msa:find:2:base-scale}
%%	There exists a constant $\alpha > 0$ such that the following holds.
%	Let $\LL \in \mbn$, $\pp \in (0,1)$ and $\XX_0 \sim \Bern(\pp)^{\bbx(\LL)}$.
%	Then,
%	\[
%		\PP(\LL, \pp)
%	\ge
%		1 - \expb{ - \LL \exp{ - \alpha / \pp } }
%	\Qif
%		\LL \ge \beta / \pp
%	\]
%	for two universal constants $\alpha, \beta > 0$.
%	In particular,
%	\(
%		\PP(\LL, \pp) \to 1
%	\Qas
%		\LL \to \infty
%	\Qforall
%		\pp \in (0,1).
%	\)
%\end{lem}

% This allows us to define a threshold for $\LL$ above which $\PP(\LL, \pp) \ge \tfrac12$.
% 
% \begin{defn}
% 	For $\pp \in (0,1)$,
% 	define
% 	\[
% 		\LL_\star(\pp)
% 	\cq
% 		\inf\brb{ \LL \in \mbn \midb \PP(\LL', \pp) \ge \tfrac12 \: \forall \, \LL' \ge \LL }.
% %	\Qand
% %		\CC_\star
% %	\cq
% %		\LL_\star\rbr{2^{-400}}
% 	\]
% \end{defn}

We now estimate the probability that a \scale\kk box is weakly expandable.
Recall that
\[
	\QQ_\kk(\eps)
\Quad{denotes the probability that}
	\Bern(\eps)^{\bbx_\kk}
\Quad{is weakly expandable}
	\text{at scale $\kk$}.
\]
%\[
%	\QQ_\kk(\eps)
%\cq
%	\pr{ \Bern(\eps)^{\bbx_\kk} \ \text{is expandable at scale $\kk$} }.
%\]

\begin{lem}[Probability at \Scales\kk]
\label{res:msa:find:2:multi-scale}
	Let $\eps \in (0, 1)$.
	There exist $\LL_\star(\eps) \in \mbn$ and an absolute constant $\CC_\star \in \mbn$ such that,
	for all $\SEQ\LL \in \mbn^\mbn$ with $\LL_0 \ge \LL_\star(\eps)$ and $\inf_{\kk \in \mbn} \LL_\kk / \LL_{\kk-1} \ge \CC_\star$,
%	we have
	\[
		\QQ_\kk(\eps)
	\ge
		\tfrac12
	\Qforall
		\kk \in \mbn.
	\]
\end{lem}

\begin{Proof}
We prove this by induction.
The base case $\kk = 0$ is easy:
by \cref{res:msa:find:2:8-1,res:msa:find:2:base-scale},
\[
	\QQ_0(\eps)
=
	\QQ(\LL_0, \eps)
\ge
	\PP(\LL_0, \eps')
\ge
	\tfrac12
\]
for some $\eps' > 0$, independent of $\LL_0$, and provided $\LL_0$ is sufficiently large in terms of $\eps'$, and hence~$\eps$.

We now turn to higher scales.
Let $\kk \in \mbn$.
Recall that the definition of \textit{expandable} uses the renormalised lattice, where \scale*{\kk-1} sub-boxes are viewed as `sites'; they are occupied if they are \scale*{\kk-1} expandable themselves and unoccupied otherwise.
Thus, by induction, as before,
\[
	\QQ_\kk(\eps)
=
	\QQ\rbb{\LL_\kk / \LL_{\kk-1}, \QQ_{\kk-1}(\eps)}
\ge
	\QQ\rbb{\LL_\kk / \LL_{\kk-1}, \tfrac12}
\ge
	\PP\rbb{\LL_\kk / \LL_{\kk-1}, \alpha}
\ge
	\tfrac12,
\]
for some \emph{absolute} constant $\alpha > 0$, provided $\LL_\kk / \LL_{\kk-1}$ is sufficiently large in terms of this $\alpha$.
\end{Proof}

\begin{rmkt}%[Increasing the Probability $\tfrac12$]
	It is clear from the proof that we can replace ``$\tfrac12$'' by any constant less than $1$.
\end{rmkt}

\subsubsection{Dimension $\dd \ge 3$: Arbitrarily Small Density}
\label{sec:msa:find:3}

The fact that we could take $\LL_0$ to be large in terms of $\eps$ in the previous part allowed us to, in essence, make the initial bootstrap percolation `supercritical'.
Here, we fix an $\LL_0$---which, in turn, fixes a bound on the recovery rate $\mu$---and then consider all $\eps \in (0,1)$ simultaneously.
In particular, the probability of being expandable is a function of $\eps$ and tends to $0$ as $\eps \to 0$, unlike in the previous part.
We search for specific configurations, which we call \textit{cylinders}.

\begin{defn}[Cylinders]
\label{def:msa:find:3:cylinder}
	Let $\NN \in \mbn$ and $\ii \in \mbz^\dd$.
	Let
	\[
		\cyl(\ii; \NN)
	\cq
%		\brb{ \vv \in \bbx(\ii; \NN) \midb \abs{\bra{\uu_\jj}_{\jj \in [\dd]}} = 1 \ \text{where} \ \uu \cq \vv - \NN \ii }
		\brb{ \NN \ii + (\uu, ..., \uu) \midb \uu \in \bra{ -\tfrac12 \NN, ..., \tfrac12 \NN - 1 } }
	\subseteq
		\bbx(\ii; \NN)
%	\subseteq
%		\mbz^\dd
	\]
	denote the north--east/south--west diagonal of $\bbx(\ii; \NN)$.
	For $\rr \in \mbn$,
	let
	\[
		\cyl^\rr(\ii; \NN)
	\cq
		\brb{ \vv \in \bbx(\ii; \NN) \midb \dist_\infty\rbb{\vv, \: \cyl(\ii; \NN)} \le \rr }
	\subseteq
		\bbx(\ii; \NN)
%	\subseteq
%		\mbz^\dd
	\]
	denote its widening to radius $\rr$ in $\ell_\infty$-distance.
	We call $\cyl^\rr(\ii; \NN)$ an \textit{$\rr$-cylinder}.
	
	This defines a \textit{cylinder} at \scale0:
	set
	\(
		\cyl_0(\ii)
	\cq
		\cyl^9(\ii; \LL_0).
	\)
	We define \textit{cylinders} at higher scales inductively.
	Let $\kk \in \mbn$.
	A \scale\kk configuration is a \textit{cylinder} if the renormalised lattice configuration indicating whether a \scale*{\kk-1} configuration is a cylinder is itself a $9$-cylinder (at \scale0).
	We denote the \scale\kk cylinder with spatial index $\ii \in \mbz^\dd$ by $\cyl_\kk(\ii)$.
\end{defn}

%	We now define cylinders at higher scales iteratively, in a fractal nature.
%	Let $\kk \in \mbn_{\ge1}$.
%	Tessellate $\bbx_\kk(\ii)$ with \scale*{\kk-1} sub-boxes:
%	\[
%		\bbx_\kk(\ii)
%	=
%		\cup_{\jj \in \bbx(\ii'; \LL_\kk / \LL_{\kk-1})}
%		\bbx_{\kk-1}(\jj)
%	\Quad{for some}
%		\ii' \in \mbz^\dd.
%	\]
%	The configuration of $\bbx_\kk(\ii)$ is a \textit{cylinder at \scale\kk} if each \scale*{\kk-1} box with spatial index $\jj \in \cyl^9(\ii'; \LL_\kk / \LL_{\kk-1}) \subseteq \bbx(\ii'; \LL_\kk / \LL_{\kk-1})$ is a cylinder at \scale*{\kk-1}.
%	Informally,
%		a configuration is a \scale\kk cylinder if,
%		viewing a \scale*{\kk-1} sub-box as `occupied' if it is a \scale*{\kk-1} cylinder,
%		the set of `occupied' tessellating sub-boxes forms a cylinder.

%Key is that cylinders are weakly expandable.
%They thus become and remain almost full under good evolution, by \cref{res:msa:good:cons:mod-be}.

\begin{lem}[Weakly Expandable]
\label{res:msa:find:3:expandable}
%	Suppose that $\AA_\kk = 8$ for all $\kk \in \mbn$.
	Let $\kk \in \mbn$.
	Then, a \scale\kk cylinder is weakly expandable.
\end{lem}

\begin{Proof}
\Scale0 cylinders have `radius' $9$ and thus are weakly expandable (at \scale0).
A \scale\kk cylinder is defined to be a collection of \scale*{\kk-1} cylinders, placed together in the form of a \scale0 $9$-cylinder.
It is thus weakly expandable (at \scale\kk), by induction.
\end{Proof}

%Cylinders are weakly expandable.
A consequence of weak expandability is that cylinders
become and remain weakly almost full under good evolution, by \cref{res:msa:good:cons:mod-be}; in particular, they survive for time $\exp{ 3^{-\kk} \LL_\kk^{\dd-1} } \TT_\kk$ \whp, by \cref{res:msa:long-surv}.
It remains to estimate the probability of seeing a cylinder configuration.
Clearly, this is translation-invariant.
We thus abbreviate
$\cyl^\rr(\NN) \cq \cyl^\rr(0; \NN)$ and $\cyl_\kk \cq \cyl_\kk(0)$.

\begin{lem}[Volume]
\label{res:msa:find:3:vol-prob}
	For $\rr, \NN \in \mbn$ and $\kk \in \mbn$,
	we have
	\[
		\abs{ \cyl^\rr(\NN) }
	\le
		(2 \rr + 1)^\dd \NN
	\Qand
		\abs{ \cyl_\kk }
	\le
		20^{\dd (\kk+1)} \LL_\kk.
	\]
	In particular, if $\eps > 0$ and $\XX \sim \Bern(\eps)^{\mbz^\dd}$, then
	\[
		\pr{ \cyl_\kk \subseteq \XX }
	=
		\eps^{ \abs{\cyl_\kk} }
	\ge
		\expb{ - 20^{\dd (\kk+1)} \LL_\kk \log(1/\eps) }.
%	\ge
%		\expb{ - \LL_\kk^{1.01} }.
	\]
\end{lem}

\begin{Proof}
The first claim is a simple counting exercise.
The second claim follows by induction:
\[
	\abs{ \cyl_\kk }
\le
	\abs{ \cyl^9(\LL_\kk / \LL_{\kk-1}) }
\cdot
	\abs{ \cyl_{\kk-1} }
\le
	\cdots
\le
	\rbb{ 20^{\dd \kk} \LL_\kk / \LL_0 }
\cdot
	\abs{ \cyl_0 }
\le
	20^{\dd (\kk+1)} \LL_\kk,
\]
using $2 \rr + 1 \le 20$ when $\rr = 9$.
The third claim is an immediate consequence of the second.
\end{Proof}

Importantly, the volume is roughly linear in $\LL_\kk$, since $e^\kk = \LL_\kk^{\oh1}$.
Thus, if our current box has spatial length $\exp{\nn^{1+\oh1}}$, then we can search for cylinders on its exterior of spatial length $\nn$.
%, if the $\oh1$ term is suitable.

%\begin{cor}[Probability]
%\label{res:msa:find:3:prob}
%	Let $\eps > 0$ and $\XX \sim \Bern(\eps)^{\mbz^\dd}$.
%	Let $\kk \in \mbn$.
%	Then,
%	\[
%		\pr{ \cyl_\kk \subseteq \XX }
%	=
%		\eps^{ \abs{\cyl_\kk} }
%	\ge
%		\expb{ - 20^{\dd (\kk+1)} \LL_\kk \log(1/\eps) }.
%%	\ge
%%		\expb{ - \LL_\kk^{1.01} }.
%	\]
%\end{cor}

\section{Local Survival of Bootstrap Percolation with Recovery}
\label{sec:sur}

We now apply the multi-scale analysis developed in the previous section to establish local survival of bootstrap percolation with recovery in the two regimes of interest:
\begin{itemize}[noitemsep]
	\item 
	$\dd \ge 3$ with small, fixed recovery rate $\mu$ and arbitrarily small initial density $\eps$;
	
	\item 
	$\dd = 2$   with small, fixed initial density $\eps$ and arbitrarily small recovery rate $\mu$.
\end{itemize}

We start by outlining the overarching approach to establishing local survival in \S\ref{sec:sur:outline}.
We then make this approach rigorous in \S\ref{sec:sur:grow}, assuming that we can find certain, `suitably-persistent' sources of infection.
Finally, we choose certain parameters in \S\ref{sec:sur:params} and show that this choice is appropriate for the existence of these `suitably-persistent' sources of infection, concluding the proof.

\subsection{Outline}
\label{sec:sur:outline}

We are going to use boxes which survive for a long time---we call them \textit{persistent}---to grow the infection.
Imagine tessellating an external face of a \scale*{\kk+1} box with \scale\kk boxes.
Suppose that the main \scale*{\kk+1} box is almost full and there exists a persistent \scale\kk sub-box adjacent to one of its faces.
This sub-box is almost full for a long time.
This `seed' then allows the infection to spread across the entire external face of the main box, provided $\LL_{\kk+1}$ is not too large in terms of $\LL_\kk$, adding a layer of \scale\kk sub-boxes to the main \scale*{\kk+1} box.
We can then repeat this process:
look at the next external face and search for a persistent sub-box;
use this sub-box to grow the main box by another layer.
Ideally, we would be able to continue this until the main box becomes the size of a \scale*{\kk+2} box.
This is the fundamental principle for growing the infection.

\cref{res:msa:long-surv} says that weakly-expandable configurations last for a long time \whp. We use~these when looking for persistent configurations.
The actual implementation differs slightly depending on whether $\dd = 2$ or $\dd \ge 3$.
The reason for this is due to the difference in the probability of finding an expandable configuration in these two cases; recall \S\ref{sec:msa:find}.
As such, some of the numerical definitions in this section differ slightly between the two cases.
The fundamental principle is the same, though.

\smallskip

The above describes how to use \scale\kk boxes to grow a \scale*{\kk+1} box into a \scale*{\kk+2} box.
The ratio of the spatial lengths of \scale\kk and \scale*{\kk+1} boxes need to be roughly $1/\pp_\kk$, the probability that a \scale\kk box is expandable.
This is so that we can find a persistent box on the external face of the \scale*{\kk+1} box.
This is fine in dimension $\dd = 2$, since $\pp_\kk \asymp 1$, but $\pp_\kk$ is exponentially small in $\LL_\kk$ when $\dd \ge 3$, meaning that $\LL_{\kk+1}$ needs to be exponential in $\LL_\kk$.~%
The \scale\kk boxes do not survive long enough to spread the infection throughout a \scale*{\kk+2}~box.

To remedy this in dimension $\dd \ge 3$, we introduce an increasing function $\ff : \mbn \to \mbn$.
We use \scale\kk boxes to grow the infection from \scale{\ff(\kk)} to \scale{\ff(\kk+1)}. We require $\LL_{\ff(\kk)}$ to be exponential in $\LL_\kk$ so that a persistent \scale\kk box can be found on the external face of a \scale{\ff(\kk)} box. Importantly, though, $\LL_{\ff(\kk+1)}$ will be much smaller than exponential in $\LL_{\ff(\kk)}$ and persistent \scale\kk box will survive long enough to spread the infection throughout the \scale{\ff(\kk+1)} box.

We again use an iterative procedure, as we have done so often throughout this paper.
We start by assuming that we have a completely infected region of spatial length $\ff(0)$.
We then grow this region, using the persistent sub-box expansion of \cref{res:sur:grow:spread:one}, until it reaches spatial length $\ff(1)$.
This passes through many scales: $\ff(1) \ne \ff(0) + 1$.
We then change from using \scale0 sub-boxes to using \scale1 sub-boxes, growing until $\ff(2)$.
We then change to \scale2 sub-boxes, growing until $\ff(3)$, etc.
We call such expansions \textit{transitions}; $\ff(\kk)$ to $\ff(\kk+1)$ is the \textit{$\kk$-th transition}.

\smallskip

To unify our approach and notation, we let $\ff(\kk) \cq \kk + 1$ in dimension $\dd = 2$. Then, $\ff(\kk+1) = \ff(\kk) + 1 = \kk + 2$.
This way, we can use the $\ff$-notation for all dimensions.

\subsection{Growing the Infection via Persistent Sub-Boxes}
\label{sec:sur:grow}

The first matter at hand is making precise the definition of \textit{persistent} alluded to in the outline.

\begin{defn}[Persistent Boxes]
\label{def:sur:grow:def}
	Let $\kk \in \mbn$.
	A \scale\kk box is \textit{persistent} if its configuration is almost full at time $\TT_\kk$ and has good evolution for
	\(
		\MM'_\kk
	\cq
		\exp{ \LL_\kk^{\dd-1.01} }
	\)
	rounds.
%	where
%	\[
%		\MM'_\kk
%	\cq
%	\begin{cases}
%		??
%	&\text{when}\quad
%		\dd = 2;
%	\\
%		\exp{\LL_\kk^{\dd-1.01}}
%	&\text{when}\quad
%		\dd \ge 3.
%	\end{cases}
%	\]
	
%	A consequence of this is that
	By \cref{res:msa:good:cons:pres},
	such a configuration is almost full at all times $\mm \TT_\kk$ with $\mm \in [\MM'_\kk]$.
\end{defn}

This value of $\MM'_\kk$ is chosen to be slightly smaller than the number $\MM_\kk = \exp{ 3^{-\kk} \LL_\kk^{\dd-1} }$ of steps for which a box has good evolution \whp, as estimated in \cref{res:msa:long-surv}.
Indeed,
%$\MM'_\kk \le \MM_\kk$ if
%\[
%	\LL_\kk^{\dd-1.01}
%\le
%	3^{-\kk} \LL_\kk^{\dd-1},
%\Qie
%	\LL_\kk \ge 3^{100\kk}.
%\]
\[
	\MM'_\kk
\le
	\MM_\kk
%\Quad{if and only if}
\Quad{is equivalent to}
	\LL_\kk^{\dd-1.01}
\le
	3^{-\kk} \LL_\kk^{\dd-1},
%\Quad{if and only if}
\Quad{which is equivalent to}
	\LL_\kk
\ge
	3^{100\kk}.
\]
Our scales will grow super-exponentially; this inequality will hold for all $\kk \in \mbn$ if $\LL_0$ is large enough.

%Later, we define \textit{cylinders} precisely and show that these are persistent \whp.
%For now, we just use the abstract definition of \textit{persistent} and derive consequences under assumptions on their existence.

We use these persistent boxes to spread infection over the face of a larger box.
Consider a \scale\ell box. Tessellate its external faces with \scale\kk boxes, for some $\kk < \ell$.
Importantly, we do not assume that $\ell = \kk+1$;
this would be sufficient for $\dd = 2$, but we need a greater level of generality when $\dd \ge 3$.
Rather, we apply this later with $\ell = \ff(\kk)$, as outlined earlier.
We require there to be a persistent sub-box in every \scale\kk `slice' of the \scale\ell box:
	a \textit{\scale\kk slice} of a \scale\ell box is a $(\dd-1)$-dimensional hyperplane of $(\LL_\ell / \LL_\kk)^{\dd-1}$ \scale\kk sub-boxes.
%There are $\LL_\ell / \LL_\kk$ \scale\kk slices in each of the $\dd$ dimensions.

We now show, using the modified bootstrap-expansion result (\cref{res:msa:good:cons:mod-be}), that if an almost-full box has a neighbouring box which has a persistent box in every slice, then the infection spreads from the first box to the neighbour, under joint good evolution.

The reader is encouraged to picture the case $\ell = \kk+1$, at least on their first reading.
All the ideas are the same for general $\ell > \kk$; the difference is only needed in the application when $\dd \ge 3$.

\begin{prop}[Spread: One Step]
\label{res:sur:grow:spread:one}
	Let $\ell, \kk \in \mbn$ with $\kk < \ell$.
	Let $\ii \in \mbz^\dd$ and let $\ii' \in \mbz^\dd$ be an $\ell_1$ neighbour of $\ii$, ie $\dist_1(\ii, \ii') = 1$.
	Write
		$\bbx_\ell \cq \bbx_\ell(\ii)$
	and
		$\bbx_\ell' \cq \bbx_\ell(\ii')$.
	Suppose
		that $\bbx_\ell$ is almost full initially
	and
		that $\bbx_\ell'$ has a persistent sub-box in every \scale\kk slice.
	Suppose also that
		every \scale\kk sub-box of both $\bbx_\ell$ and $\bbx_\ell'$ has good evolution in each \scale\kk timestep until time $2 \dd \LL_\ell^2 \TT_\ell$.
	Then, both $\bbx_\ell$ and $\bbx_\ell'$ are almost full at time $2 \dd \LL_\ell^2 \TT_\ell$.
\end{prop}

\begin{Proof}
The fact that each \scale\kk sub-box has good evolution in each \scale\kk timestep clearly implies that each of the \scale\ell boxes has good evolution in each \scale\ell timestep.
Indeed,
	a higher scale permits \emph{some} bad evolution at lower scales,
	but here we are assuming that this is \emph{none}.
Good evolution preserves the almost full property (\cref{res:msa:good:cons:pres}). Thus, $\bbx_\ell$ is almost full at all times $\mm \TT_\ell$ with $\mm \in [2 \dd \LL_\ell^2]$.
We add one layer of \scale\kk boxes at a time; there are at most $\LL_\ell / \LL_\kk \le \LL_\ell$ layers.
Each layer is filled in at most $(\dd-1) \LL_\ell$ spreading steps, since this bounds the $\ell_1$ diameter of a slice.
In the first layer, each spreading step takes a \scale\ell timestep; in later layers, it takes only a single \scale\kk timestep, as we show below.
Hence, the total time is of order $(\dd - 1) \LL_\ell \TT_\ell + \dd \LL_\ell^2 \TT_\kk$.
%We add one layer of \scale\kk boxes at a time.
%The first layer takes at most $(\dd-1) \LL_\ell$ \scale\ell timesteps; for later layers, each spreading step takes only a single \scale\kk timestep, as we show below.
%The first layer takes at most $(\dd-1) \LL_\ell$ \scale\ell timesteps; later layers need only \scale\kk timesteps, as we show below.
%We add one layer of \scale\kk boxes at a time. Each of these intervals is a \textit{round} which will contain $(\dd-1) \LL_\ell$ \scale\ell timesteps, each of which takes time $\TT_\ell$.
%There will be $\LL_\ell / \LL_\kk \le \LL_\ell$ rounds.
%Hence looking at final time order $\dd \LL_\ell^2 \TT_\ell$.

In each \scale\ell timestep,
every \scale\kk sub-box in $\bbx_\ell$ starts some \scale\kk timestep almost full,
	by \cref{res:msa:good:cons:all-subbox:all-scales}.%
	\footnote{This actually only needs $\bbx_\ell$ to have good evolution in that timestep, not every sub-box to have good evolution}
Associate to a \scale\kk sub-box
	in the external \scale\kk face of $\bbx_\ell$
the \scale\kk timestep in which the adjacent \scale\kk sub-box
	in the internal \scale\kk face of $\bbx_\ell$
starts almost full.

Given this set-up, we are now able to proceed with spreading infection in the first layer.
Consider first the persistent \scale\kk sub-box
	in the external \scale\kk face of $\bbx_\ell$
and its $\ell_1$ neighbours
	in the external face.
Each neighbour gets infected via the persistent box and its adjacent box
	in the internal face
during its associated \scale\kk timestep.
Thus, all $\ell_1$-neighbours of the original persistent sub-box become almost full during the first \scale\ell timestep.
They remain almost full due to the assumption of perpetual good evolution.
Iterating this $(\dd-1) \LL_\ell$ times, which is the $\ell_1$ diameter of a $(\dd-1)$-dimensional $\LL_\ell$-length box, the entire external face becomes infected:
	all its \scale\kk sub-boxes become, and remain, almost full.

We now extend this to multiple layers.
The set-up is not exactly the same as before, as now the internal \scale\kk face in question is the most recently added layer.
This, by assumption, consists entirely of almost full boxes.
Thus, we do not need to wait for the entire \scale\ell timestep to find an appropriate \scale\kk timestep.
We just perform standard bootstrap expansion using the persistent sub-boxes as the seeds.
It takes at most $\dd \LL_\ell^2$ \scale\kk timesteps to spread throughout the \scale\ell box $\bbx_\ell'$ this way, resulting in all \scale\kk sub-boxes being almost full.
%At the end, the \scale\ell box $\bbx_\ell'$ consists entirely of almost full \scale\kk boxes.
In particular, it is almost full.

The total time taken is thus at most
\(
	(\dd-1) \LL_\ell \TT_\ell
+	\dd \LL_\ell^2 \TT_\kk
\le
	2 \dd \LL_\ell^2 \TT_\ell.
\)
\end{Proof}

This leads us to yet another type of spread of infection between boxes.
As always, we only control boxes if they have appropriately good evolution.
An almost-full \scale\ell box spreads infection to an $\ell_1$-neighbouring \scale\ell box if each of the \scale\kk slices of that box contains a persistent sub-box.
We introduce notation for this to make everything less cumbersome.

\begin{nota}[Persistent Sub-Box in All Slices]
	Let $\ell, \kk \in \mbn$ with $\kk < \ell$ and $\ii, \ii' \in \mbz^\dd$.
	Let $\pers*\kk[\ii']$ denote the event that \scale\kk box $\bx_\kk(\ii'; 0)$ is persistent.
	Let $\pers{\ell, \kk}[\ii]$ denote the event that each of the $\dd \LL_\ell / \LL_\kk$ \scale\kk slices of the \scale\ell box $\bx_\ell(\ii; 0)$ contains a persistent \scale\kk sub-box,
	other than its central \scale\kk sub-box.
\end{nota}

We emphasise here that \textit{persistent} starts from time $0$, \emph{regardless} of when the box is first considered.
It will also be convenient to set up notation for good evolution for a box at sub-scales, in the form of \cref{res:sur:grow:spread:one}; recall \cref{def:msa:good:def:evo}.
We also note that $\pr{\pers*\kk[\ii']}$ is independent of $\ii'$, by translational invariance. We write $\pr{\pers*\kk}$ to denote this value.

\begin{nota}[Good Evolution]
	Let $\ell, \kk \in \mbn$ with $\kk < \ell$.
	Let $\gevo{\ell, \kk}[\ii][\SS]$ denote the event that all \scale\kk sub-boxes tessellating the \scale\ell box $\bx_\ell(\ii; \SS)$,
		both in space and time,
	have good evolution.
\end{nota}

The following corollary is a simple iteration of the previous spreading proposition.
It does not only start at time $\SS = 0$; rather, $\SS \in \mbr_+$ is general. Included in its hypotheses is the requirement that the persistent boxes survive from time $0$ for sufficiently long.
%	---namely, to $\SS + 2 \dd \LL_\ell^2 \TT_\ell \NN$.

\begin{cor}[Spread: Transition]
\label{res:sur:grow:spread:trans}
	Let $\NN \in \mbn$ and $\ii_0 \in \mbz^\dd$;
	let $\bbx \cq \bbx(\ii_0; \NN) \subseteq \mbz^\dd$ be a collection of spatial indices, centred at $\ii_0$.
	Let $\ell, \kk \in \mbn$ with $\ell > \kk$.
	Let $\SS \in \mbr_+$ and assume that $\SS + 2 \dd^2 \LL_\ell^2 \TT_\ell \NN \le \MM'_\kk \TT_\kk$.
	Suppose that $\bbx_\ell(\ii_0)$ is almost full at time $\SS$.
	Suppose also that
	\[
		\pers{\ell, \kk}[\ii]
	\Qand
		\gevo{\ell, \kk}[\ii][\SS + (\mm-1) \TT_\ell]
	\Quad{both hold for all}
		\ii \in \bbx
	\Qand
		\mm \in [2 \dd^2 \LL_\ell^2 \NN].
	\]
	Then, $\bbx_\ell(\ii)$ is almost full at time $\SS + 2 \dd^2 \LL_\ell^2 \TT_\ell \NN$ for all $\ii \in \bbx$ simultaneously.
\end{cor}

\begin{Proof}
The statement might seem a little confusing, but the conditions are precisely what we need in order to apply the spreading-to-neighbours result of \cref{res:sur:grow:spread:one} at each step.
The $\ell_1$~diameter of $\bbx$ is at most $\dd \NN$, thus at most this many steps are required to spread the infection to all of $\bbx$.
Each step takes time $2 \dd \LL_\ell^2 \TT_\ell$, as in \cref{res:sur:grow:spread:one} and there are $\dd \NN$ such steps.

Importantly, persistent boxes persist for time $\MM'_\kk \TT_\kk$ and $\MM'_\kk \TT_\kk \ge \SS + 2 \dd^2 \LL_\ell^2 \TT_\ell \NN$, by assumption.
This means that they can be used in the interval $\coi{ \SS, \SS + 2 \dd^2 \LL_\ell^2 \TT_\ell \NN }$, even though this interval does not start from time $0$ and the time that persistent boxes last starts from time $0$.

The result now just follows from a simple iteration of \cref{res:sur:grow:spread:one}.
\end{Proof}

We apply \cref{res:sur:grow:spread:trans} with different values of $\SS$, $\NN$ and $\pp_\kk$ depending on whether $\dd = 2$ or $\dd \ge 3$.
However, the general form used is the same.
In both cases, we use $\ell = \ff(\kk)$, as insinuated previously.
%	when $\dd = 2$, we have $\ff(\kk) = \kk+1$,
%	whilst it is more complicated when $\dd \ge 3$.
We use \scale\kk boxes to transition from \scale{\ff(\kk)} to \scale{\ff(\kk+1)}.

We are going to apply \cref{res:sur:grow:spread:trans} with $\NN \cq \NN_\kk$, where $\NN_0 \cq \LL_0$ and
\[
	\NN_\kk
\cq
	\LL_{\ff(\kk+1)} / \LL_{\ff(\kk)}
\Qfor
	\kk \in \mbn,
\]
which is the spatial length of the tessellation of a \scale{\ff(\kk+1)} box by \scale{\ff(\kk)} sub-boxes.
The choice of $\SS \cq \SS_\kk$ is slightly more nuanced:
	it corresponds to the start-time of the $\kk$-th transition.
The first transition is initiated at time $0$;
so, we set $\SS_0 \cq 0$.
The $\kk$-th transition
%	from $\ff(\kk)$ to $\ff(\kk+1)$,
takes time $2 \dd^2 \LL_{\ff(\kk)}^2 \TT_{\ff(\kk)} \NN_\kk$,
	in accordance with \cref{res:sur:grow:spread:trans};
so, we set
\[
	\SS_{\kk+1}
\cq
	\SS_\kk
+	2 \dd^2 \LL_{\ff(\kk)}^2 \TT_{\ff(\kk)} \NN_\kk
\Qfor
	\kk \in \mbn.
\]
We need this $(\NN, \SS) = (\NN_\kk, \SS_\kk)$ to satisfy the restriction of \cref{res:sur:grow:spread:trans} and also for the error term in \cref{res:sur:params:3:prob} to be sufficiently small%
	---namely, to be summable over $\kk \in \mbn$, to later apply a Borel--Cantelli argument.
We introduce some notation to abbreviate the conditions required.

\begin{nota}%[Conditions and Parameters for Growth]
	For $\kk \in \mbn$,
	use the following notation:
	\[
		\NN_0
	&\cq
		\mathrlap{\LL_0,}
	\hspace{5em}
		\mathllap{\NN_\kk}
	\cq
		\LL_{\ff(\kk+1)} / \LL_{\ff(\kk)};
	\\
		\SS_0
	&\cq
		\mathrlap{0,}
	\hspace{5em}
		\mathllap{\SS_{\kk+1}}
	\cq
		\SS_\kk + 2 \dd^2 \LL_{\ff(\kk)}^2 \TT_{\ff(\kk)} \NN_\kk;
		\\
		\mfC_\kk(\ii_0)
	&\cq
		\cap_{\ii \in \bbx(\ii_0; \NN_\kk), \: \mm \in [2 \dd^2 \LL_{\ff(\kk)}^2 \NN_\kk]}
		\rbb{ \pers{\ff(\kk), \kk}[\ii] \cap \gevo{\ff(\kk), \kk}[\ii][\SS_\kk + (\mm-1)\TT_{\ff(\kk)}] }.
	\]
\end{nota}

%We need the error probability in \cref{res:sur:grow:prob:trans} to be small.
%We establish the following lemma in the following parts; its precise form depends on the dimension and the choice of scale, but its conclusion is similar in the two cases.

\cref{res:sur:grow:spread:trans} shows how to do a single transition,
	ie grow a \scale{\ff(\kk)} box into a \scale{\ff(\kk+1)} box.
We now just need to iterate it.
We centre the boxes around the origin vertex, $0 \in \mbz^\dd$, in the following statement for convenience of notation. Naturally, the same statement holds for boxes centred around any other vertex, too.
We again call the statement a ``corollary''; the real work-horse result is \cref{res:sur:grow:spread:one} and we are just iterating it.

\begin{cor}[Spread: Iteratively]
\label{res:sur:grow:spread:iter}
	Suppose that $\cap_{\kk \ge \kk_0} \mfC_\kk(0)$ holds.
	Suppose also that $\bbx_{\kk_0}(0)$ is almost full initially.
	Then, $\bbx_\kk(0)$ is almost full at time $\SS_\kk$ for all $\kk \ge \kk_0$.
\end{cor}

\begin{Proof}
The proof of the first part iterates \cref{res:sur:grow:spread:trans}.
We need to make sure that the conclusion of one round of this is sufficiently strong to allow it to be applied again.
But this is easy. We assume the required conditions on persistence and good evolution in the conditions $\bra{ \mfC_\kk }_{\kk \in \mbn}$. The only other requirement is that the initial configuration is almost full; this is, indeed, implied by the previous conclusion, since
\(
	\cup_{\ii \in \bbx(0; \NN_\kk)}
	\bbx_{\ff(\kk)}(\ii)
=
	\bbx_{\ff(\kk+1)}(0)
\)%
---this is precisely why we chose this value of $\NN_\kk$, to transition from \scale{\ff(\kk)} to \scale{\ff(\kk+1)}.
\end{Proof}

In order for any of this to be of use, we need estimates on the probability that the conditions $\mfC_\kk$ hold.
In particular, we want to show that
\(
	\sumt{\kk \in \mbn}
	\pr{ \mfC_\kk(0)^c }
<
	\infty.
\)
%this way, by Borel--Cantelli,
%\[
%	\pr{ \exists \, \kk_0 \in \mbn \st \cap_{\kk \ge \kk_0} \mfC_\kk(0) \ \text{holds} }
%=
%	1.
%\]

An estimate on the probability of $\gevo{\ell, \kk}$ can be obtained from \cref{res:msa:good:prob}.
We need an estimate on the probability of $\pers{\ell, \kk}$ too.
This clearly depends on the probability $\pers*\kk$ that a given \scale\kk box is persistent.
We lower bound this probability by asking that the initial configuration is weakly expandable and survives for sufficiently long,
which we later lower bound as follows:
\[
	\pr{\pers*\kk}
\ge
\begin{cases}
	\tfrac14
&\text{when}\quad
	\dd = 2,
\\
	\tfrac12 \eps^{\abs{\cyl_\kk}}
\ge
	\tfrac12 \expb{ - 20^{\dd (\kk+1)} \LL_\kk \log(1/\eps) }
&\text{when}\quad
	\dd \ge 3;
\end{cases}
\]
see \cref{res:sur:params:2:prob,res:sur:params:3:prob} for the expandable part and \cref{res:msa:long-surv} for the survival part.

\begin{lem}[Many Good Evolution Steps]
\label{res:sur:grow:many-good-steps}
	Let $\kk \in \mbn$.
	A \scale\kk box has good evolution for its first $\MM_\kk$ steps with probability at least $\tfrac12$.
	Moreover, $\MM_\kk \ge \MM'_\kk$ if $\LL_\kk \ge 3^{100\kk}$.
\end{lem}

\begin{Proof}
The proof of \cref{res:msa:long-surv} shows that the first $\MM_\kk = \exp{3^{-\kk} \LL_\kk^{\dd-1}}$ steps all have good evolution \whp, in particular, probability higher than $\tfrac12$.
\end{Proof}

We want to control the probability that the conditions of \cref{res:sur:grow:spread:trans} hold.
Again, this is only proved up to a generic lower bound
%on $\pr{\pers*\kk}$;
$\pr{\pers*\kk} \ge \pp_\kk$;
we refine it in the specific cases later.

\begin{lem}[Probability: Transition]
\label{res:sur:grow:prob:trans}
%	Suppose that $\pr{\pers*\kk} \ge \pp_\kk$ for all $\kk \in \mbn$.
	Let $\kk \in \mbn$.
	Suppose that $\pr{\pers*\kk} \ge \pp_\kk$.
%	Recall the definition of $\mfC_\kk(0)$.
	Then,
	\[
		\qq'_\kk
	\cq
		\pr{ \mfC_\kk(0)^c }
	\le
		2 \dd^2 \LL_{\ff(\kk)}^{\dd+2} \NN_\kk^{\dd+1} \rbb{
			\expb{ - \LL_\kk^{\dd-1.01} }
		+	\expb{ - (\LL_{\ff(\kk)} / \LL_\kk)^{\dd-1} \pp_\kk }
		}.
	\]
\end{lem}

\begin{Proof}
	%
%Fix $\ii \in \bbx$ and $\mm \in [\dd \NN]$.
We first estimate the probability of good evolution.
By \cref{res:msa:good:prob},
we have
\[
	\pr{ \gevo\kk[\ii']^c }
\le
	\expb{ - \tfrac12 \PROD\AA }
\le
	\expb{ - 3^{-k-1} \LL_\kk^{\dd-1} / \LL_0^{\dd-1} }
\le
	\expb{ - \LL_\kk^{\dd-1.01} },
\]
for any timeslot.
%Abbreviate $\ell \cq \ff(\kk)$.
The event $\gevo{\ell, \kk}[\ii]$ requires all $(\LL_\ell / \LL_\kk)^\dd \le \LL_\ell^\dd$ tessellating \scale\kk sub-boxes of the \scale\kk box to have good evolution.
A union bound over these gives
\[
	\pr{ \gevo{\ell, \kk}[\ii]^c }
\le
	\LL_\ell^\dd
	\expb{ - \LL_\kk^{\dd-1.01} }.
\]

We now turn to persistence.
Let $\ell \cq \ff(\kk)$.
A given \scale\kk slice of a \scale\ell box consists of
\(
	(\LL_\ell / \LL_\kk)^{\dd-1}
%\ge
%	\LL_\ell^{2 - 2/\bb^{\ell-\kk}}
\)
tessellating \scale\kk sub-boxes.
Let $\mci$ denote the spatial indices of the non-central sub-boxes in one such slice.
The events that different sub-boxes are persistent are independent.~%
Thus,
\[
	\pr{ \rbb{ \cup_{\ii' \in \mci} \pers*\kk[\ii'] }^c }
=
	\pr{ \cap_{\ii' \in \mci} \pers*\kk[\ii']^c }
&
=
	\prodt{\ii' \in \mci}
	\pr{ \pers*\kk[\ii']^c }
\\&
\le
	\rbb{ 1 - \prt{\pers*\kk} }^{\abs \mci}
%\\&
\le
	\expb{ - \rbb{ (\LL_\ell / \LL_\kk)^{\dd-1} - 1 } \pp_\kk }.
\]
We now perform a union bound over all $\dd \LL_\ell / \LL_\kk \le \LL_\ell$ slices:
\[
	\pr{ \pers{\ell, \kk}[\ii]^c }
\le
	e \LL_\ell \expb{ - (\LL_\ell / \LL_\kk)^{\dd-1} \pp_\kk }.
\]

Finally, we perform a union bound over the $2 \dd^2 \LL_\ell^2 \NN_\kk^{\dd+1}$ pairs $(\ii, \mm) \in \bbx(\ii_0; \NN_\kk) \times [2 \dd^2 \LL_\ell^2 \NN_\kk]$.
%\[
%&	\pr{
%		\cap_{\ii \in \bbx(\ii_0; \NN), \: \ell \in [\dd \NN_\kk]}
%		\rbb{ \pers{\ell,\kk}[\ii] \cap \gevo{\ell,\kk}[\ii][\SS + (\mm-1)\TT_\kk] }
%	}
%\\&\qquad
%\ge
%	1
%-	2 \dd^2 \LL_\ell^{\dd+1} \NN^{\dd+1} \rbb{
%		\expb{ - \LL_\kk^{\dd-1.01} }
%	+	\expb{ - (\LL_\ell / \LL_\kk)^{\dd-1} \prt{\pers*\kk} }
%	}.
%\]
	%
\end{Proof}

%Finding a persistent box is almost the same as finding an expandable configuration.

%It remains to choose the scales and show that
We need to choose the scales and the function $\ff$ precisely and show that
\[
	\SS_{\kk+1}
=
	\SS_\kk + 2 \dd^2 \LL_{\ff(\kk)}^2 \TT_{\ff(\kk)} \NN_\kk
\le
	\MM'_\kk \TT_\kk
\Qand
	\sumt{\kk \in \mbn}
	\qq'_\kk
<
	\infty;
\]
this includes lower bounding $\pr{\pers*\kk} \ge \pp_\kk$.
We do not need to consider \emph{all} $\kk \in \mbn$, only $\kk$ \emph{sufficiently large}.
We emphasise that we \emph{are not} allowed to let $\LL_0$ depend on the initial density $\eps$ in dimension $\dd \ge 3$: this would require the recovery rate $\mu$ to depend on $\eps$.
We \emph{are} allowed, however, to choose $\kk_0$ depending on $\eps$.
Given choices satisfying these conditions, we are able to conclude local survival.

\begin{thm}[Local Survival]
\label{res:sur:grow:local-survival}
	Suppose that we have chosen the scales, the function $\ff$ and reals $\SEQ\pp$ such that $\pr{\pers*\kk} \ge \pp_\kk$ for all $\kk \in \mbn$.
	Suppose that there exists $\kk_0 \in \mbn$ such that
	\(
		\SS_{\kk+1}
	\le
		\MM'_\kk \TT_\kk
	\Qforall
		\kk \ge \kk_0
	\Quad{and that}
		\sumt{\kk \in \mbn}
		\qq'_\kk
	<
		\infty.
	\)
%	Suppose that $\bbx_{\kk_0}(0)$ is initially almost full.
	Then,
	\[
		\pr{ \bra{ \tt \in \mbr_+ \mid \textup{origin $0 \in \mbz^\dd$ is infected at time $\tt$} } \ \textup{is unbounded} }
	>
		0.
	\]
	In fact, by ergodicity and translational invariance, the process survives locally almost surely.
\end{thm}

\begin{Proof}
The convergence of $\sumt{\kk \in \mbn} \qq'_\kk$ means that we may assume that $\sumt{\kk \ge \kk_0} \qq'_\kk < 1$, increasing $\kk_0$ if necessary.
Thus, $\pr{ \mfC_{\ge \kk_0} } > 0$, where $\mfC_{\ge \kk_0} \cq \cap_{\kk \ge \kk_0} \mfC_\kk(0)$; indeed, by a union bound,%
\[
	\pr{ \mfC_{\ge \kk_0} }
=
	1 - \pr{ \cup_{\kk \ge \kk_0} \mfC_\kk(0)^c }
\ge
	1 - \sumt{\kk \ge \kk_0} \pr{ \mfC_\kk(0)^c }
=
	1 - \sumt{\kk \ge \kk_0} \qq'_\kk
>
	0.
\]

The event $\mfC_{\ge \kk_0}$ does not depend on the evolution in $\bbx_{\kk_0}(0) \times \coi{0, \SS_{\kk_0} }$.
Indeed, the \textit{good evolution} part depends only on times after $\SS_{\kk_0}$, and the \textit{persistence} part only on boxes outside $\bbx_{\kk_0}(0)$: the only \scale\kk sub-box meeting $\bbx_{\kk_0}(0)$ is the central sub-box $\bbx_\kk(0)$ of the origin tile, which $\pers{\ff(\kk), \kk}[0]$ excludes.
Thus, the event
\(
	\mfA_{\kk_0}
\)
that
	every vertex of $\bbx_{\kk_0}(0)$ is infected at time $0$ and none recovers before time $\SS_{\kk_0}$
depends only on
	the initial configuration and the recovery clocks within $\bbx_{\kk_0}(0)$ over $\coi{0, \SS_{\kk_0}}$.
So,
	it is independent of $\mfC_{\ge \kk_0}$.
Further, $\pr{\mfA_{\kk_0}} > 0$.
On $\mfA_{\kk_0}$, the box $\bbx_{\kk_0}(0)$ stays fully infected, and hence almost full, throughout $\coi{0, \SS_{\kk_0}}$.
Combining these, we obtain
\[
	\pr{ \mfA_{\kk_0} \cap \mfC_{\ge \kk_0} }
=
	\pr{ \mfA_{\kk_0} } \pr{ \mfC_{\ge \kk_0} }
>
	0.
\]

On this event, $\bbx_\kk(0)$ is almost full at time $\SS_\kk$ for all $\kk \ge \kk_0$, by \cref{res:sur:grow:spread:iter}, and hence expandable, by \cref{res:msa:good:def:almost-full-implies-expandable}.
Moreover, $\mfC_\kk(0) \subseteq \gevo{\ff(\kk), \kk}[0][\SS_\kk]$, so $\bbx_\kk(0)$ has good evolution at \scale\kk over the round $\coi{\SS_\kk, \SS_\kk + \TT_\kk}$.
Thus, \cref{res:msa:good:cons:all-subbox:all-scales} applies: every vertex of $\bbx_\kk(0)$ is infected at some time in $\coi{\SS_\kk, \SS_\kk + \TT_\kk}$.
Fix a vertex $\xx \in \mbz^\dd$.
Then, $\xx \in \bbx_\kk(0)$ for all sufficiently large $\kk$ since $\bbx_\kk(0) \uparrow \mbz^\dd$. Hence, $\xx$ is infected during each such round $\coi{\SS_\kk, \SS_\kk + \TT_\kk}$; as $\SS_\kk \uparrow \infty$, these times are unbounded.
Thus, on $\mfA_{\kk_0} \cap \mfC_{\ge \kk_0}$, every vertex is infected at an unbounded set of times.
Writing $\mcf$ for this local survival event, we have shown $\mfA_{\kk_0} \cap \mfC_{\ge \kk_0} \subseteq \mcf$, and so $\pr{\mcf} > 0$.

The event $\mcf$ is invariant under every spatial shift $\theta_\yy$ ($\yy \in \mbz^\dd$):
	the shifts permute the vertices of $\mbz^\dd$ and the process is $\theta$-equivariant (\S\ref{sec:intro:model}),
	so the condition that \emph{every} vertex be infected at unbounded times is preserved.
Since the driving measure is ergodic under these shifts (\S\ref{sec:intro:model}), $\pr{\mcf} \in \bra{0, 1}$.
As $\pr{\mcf} > 0$, we conclude that $\pr{\mcf} = 1$.
This is local survival almost surely.
\end{Proof}

It remains to choose our parameters in a suitable manner, which depends on the dimension.

\subsection{Choice of Parameters}
\label{sec:sur:params}

The particular choice is different in dimension $\dd = 2$ compared with $\dd \ge 3$.

\subsubsection{Dimension $\dd = 2$}
\label{sec:sur:params:2}

%Recall from \cref{res:msa:find:2:multi-scale} that the probability of being weakly expandable is at least $\tfrac12$,
%provided $\LL_0 \ge \LL_\star(\eps^{400})$ and $\LL_\kk / \LL_{\kk-1} \ge \CC_\star = \LL_\star(\tfrac12)$.

%To this end, we need to set our scales appropriately.
%We thus take the following scales.

We place the following conditions on our choice of parameters.

\begin{defn}%[Choice of Parameters]
\label{def:sur:params:2:params}
	Assume that $\LL_{\kk+1} = 4 \max\bra{\kk^2, \CC_\star} \LL_\kk$ for all $\kk \in \mbn$, where $\CC_\star \in \mbn$ is from \cref{res:msa:find:2:multi-scale}; we may assume that $\CC_\star \ge 6$.
	% Assume that $\LL_0 \ge \LL_\star(\eps)$ from \cref{res:msa:find:2:multi-scale}.
	Set $\ff(\kk) \cq \kk+1$ for $\kk \in \mbn$.
	For $\kk \in \mbn_{\ge1}$, set $\AA_\kk \cq \tfrac13 (\LL_\kk / \LL_{\kk-1})^{\dd-1}$.
	Set $\pp_\kk \cq \tfrac14$ for $\kk \in \mbn$.
\end{defn}

We begin by confirming that this is a valid choice of parameters.

\begin{lem}%[Validity of Scales]
\label{res:sur:params:2:valid}
	\cref{con:msa:scale-params} holds if $\LL_0 \ge 4 \CC_\star$.
	Moreover,
	for all $\kk \in \mbn$ sufficiently large,
	\[
		\LL_\kk^{0.01}
	\ge
		3^{\kk+1} \LL_0^{\dd-1}
	\Quad{and}
		\LL_\kk
	\le
		\LL_{\kk-1}^2.
	\]
\end{lem}

\begin{Proof}
For \cref{con:msa:scale-params},
we have $\LL_\kk / \LL_{\kk-1} \ge 4 \CC_\star$, so
\(
	\AA_\kk
\ge
	\tfrac13 (4 \CC_\star)^{\dd-1}
\ge
	8
\)
since $\CC_\star \ge 6$.
Also,
\(
	\LL_{\kk-1}
\ge
	(4 \CC_\star)^{\kk-1} \LL_0
\ge
	(4 \CC_\star)^\kk
\ge
	\LL_\kk / \LL_{\kk-1},
\)
so $\LL_\kk \le \LL_{\kk-1}^2$ and
\(
	\BB_\kk
=
	\log \LL_\kk / \log \LL_{\kk-1}
\in
	(1, 2].
\)
Hence, $1 < \BB_\kk, \BB_{\kk+1} \le 2 \le \tfrac12 \AA_\kk$.
The window $10 (\LL_\kk / \LL_{\kk-1})^{2\dd} \le \TT_\kk / \TT_{\kk-1} \le \LL_\kk^{4\dd}$ is non-empty, so a valid $\SEQ\TT$ exists.
Finally, the last claim holds since $\kk \mapsto \LL_\kk$ grows super-exponentially.
\end{Proof}

We now check that $\pp_\kk$ is a legitimate lower bound on $\pr{\pers*\kk}$.

\begin{lem}%[Probability of Persistence]
\label{res:sur:params:2:pers}
	Provided $\LL_0 \in \mbn$ is sufficiently large,
	in terms of the initial density $\eps$,
	we have
	\[
		\pr{\pers*\kk}
	\ge
		\tfrac14
	=
		\pp_\kk
	\Qforall
		\kk \in \mbn.
	\]
\end{lem}

\begin{Proof}
\cref{res:msa:find:2:multi-scale} implies that the probability that a \scale\kk configuration is weakly expandable is at least $\tfrac12$.
Our scales grow super-exponentially, so $\LL_\kk \ge 3^{100\kk}$ if $\LL_0$ is sufficiently large.
Thus, \cref{res:sur:grow:many-good-steps} says that the first $\MM'_\kk$ steps have good evolution \whp, so at least $\tfrac12$.
Weak expandability and good evolution together imply persistence, as in the proof of \cref{res:msa:long-surv}.~%
They are independent, since good evolution does not depend on the initial configuration.
Hence, $\pr{\pers*\kk} \ge \tfrac14$.
\end{Proof}

Next, we verify the two necessary conditions.

\begin{lem}%[Error Probability]
\label{res:sur:params:2:prob}
	For all $\kk \in \mbn$ sufficiently large,
	we have
	\[
		\SS_{\kk+1}
	\le
		\MM'_\kk \TT_\kk
	\Qand
		\qq'_\kk
	\le
		16 \LL_{\kk+1}^4 \NN_\kk^3 \exp{ - \kk^2 }
	\le
		\exp{ - \tfrac12 \kk^2 }.
	\]
	In particular,
	\(
		\sumt{\kk \in \mbn}
		\qq'_\kk
	<
		\infty.
	\)
\end{lem}

\begin{Proof}
For the first inequality,
we first observe that $\SS_{\kk+1} \gg \SS_\kk$.
This follows from the fact that
\[
	\kk
\mapsto
	\LL_{\kk+1}^2 \TT_{\kk+1} \NN_\kk
=
	\LL_{\kk+1} \LL_{\kk+2} \TT_{\kk+1}
\]
grows super-exponentially.
This means that, in the formula
\[
	\SS_{\kk+1}
=
	\SS_\kk
+	2 \dd^2 \LL_{\kk+1}^2 \TT_{\kk+1} \NN_\kk
=
	\SS_\kk
+	2 \dd^2 \LL_{\kk+1} \LL_{\kk+2} \TT_{\kk+1},
\]
we may, in essence, ignore the $\SS_\kk$ term.
Also,
$\TT_{\kk+1} \le \LL_{\kk+1}^{4\dd} \TT_\kk$ and $\LL_{\kk+2} \le \LL_{\kk+1}^2$
by \cref{con:msa:scale-params,res:sur:params:2:valid}, respectively,
so $\log(\SS_{\kk+1} / \TT_\kk) \lesssim \log \LL_{\kk+1}$.
The inequality then follows~since
\[
	\log \MM'_\kk
=
	\LL_\kk^{\dd-1.01}
=
	\LL_\kk^{0.99}
\gg
	\log \LL_{\kk+1}.
\]

For the second inequality,
we apply \cref{res:sur:grow:prob:trans}, which is valid with $\pp_\kk = \tfrac14$ by \cref{res:sur:params:2:pers}, and show that its second term dominates:
\[
	\LL_\kk^{\dd-1.01}
\ge
	(\LL_{\kk+1} / \LL_\kk)^{\dd-1} \pp_\kk
\Quad{and the latter equals}
	\max\bra{\kk^2, \CC_\star}
\ge
	\kk^2,
\]
as $\dd = 2$.
This holds since
\(
	\LL_{\kk+1}
\ge
	\kk^2 \LL_\kk
\ge \cdots \ge
	(\kk!)^2 \LL_0
\Qforall
	\kk \in \mbn.
\)
%which grows super-polynomially.
%
The final inequality holds because 
\(
	\NN_\kk
\le
	\LL_{\kk+1}
\le
	(4 \CC_\star)^\kk (\kk!)^2
\le
	(4 \CC_\star \kk)^\kk
\le
	\exp{ \kk^2 / 20 }
\)
for $\kk$ large enough.
\end{Proof}

We have thus established local survival in dimension $\dd = 2$.
We emphasise again that we needed to take the initial spatial length $\LL_0$ sufficiently large in terms of $\eps$, not just larger than some absolute constant.
Thus, we must take the recovery rate $\mu$ to be sufficiently small in terms of $\eps$.

\begin{Proof}[Proof of \cref{res:intro:main:local-survival} when $\dd = 2$]
This is an immediate consequence of \cref{res:sur:grow:local-survival}:
\begin{itemize}[topsep=\smallskipamount, noitemsep]
	\item 
	\cref{res:sur:params:2:valid} verifies \cref{con:msa:scale-params} on the choice of scales;

	\item 
	\cref{res:sur:params:2:pers} gives $\pr{\pers*\kk} \ge \pp_\kk = \tfrac14$ and \cref{res:sur:params:2:prob} gives the other two conditions.
\qedhere
\end{itemize}
\end{Proof}

\subsubsection{Dimension $\dd \ge 3$}
%\section{Survival: Using Persistent Boxes to Grow the Infection}
\label{sec:sur:params:3}

We place the following conditions on our choice of parameters.

\begin{defn}%[Choice of Parameters]
\label{def:sur:params:3:scales}
	Let $\eps \in (0, 1)$ and assume that $\LL_0 \ge 24$.
	Set $\LL_{\kk+1} \cq \LL_\kk^{3/2}$ for $\kk \in \mbn$ and define $\ff : \mbn \to \mbn$ so that $\LL_{\ff(\kk)} = \expb{ \LL_\kk^{1.01} }$.
	For $\kk \in \mbn_{\ge1}$, set $\AA_\kk \cq \tfrac13 (\LL_\kk / \LL_{\kk-1})^{\dd-1}$;
	and, for $\kk \in \mbn$, set
	\[
		\pp_\kk
	\cq
		\tfrac12 \expb{ - 20^{\dd(\kk+1)} \LL_\kk \log(1/\eps) }.
	\]
\end{defn}

We begin by confirming that this is a valid choice of parameters.

\begin{lem}%[Validity of Scales]
\label{res:sur:params:3:valid}
	\cref{con:msa:scale-params} holds.
	Moreover, for all $\kk \in \mbn$ sufficiently large in terms of $\eps$,
	\[
		\LL_\kk^{0.01}
	\ge
		3^{\kk+1} \LL_0^{\dd-1}
	\Qand
		\max\bra{ \LL_\kk^{\dd-1}, \: 1/\pp_\kk }
	\le
		\LL_{\ff(\kk+1)}^{0.01}
	=
		\exp{0.01 \cdot \LL_\kk^{1.515}}.
	\]
\end{lem}

\begin{Proof}
Since $\LL_{\kk+1} = \LL_\kk^{3/2}$, we have $\LL_\kk = \LL_0^{(3/2)^\kk} \to \infty$ super-exponentially.
As $\expb{ \LL_\kk^{1.01} } > \LL_\kk$, the function $\ff$ is well-defined and increasing, with $\ff(\kk)$ growing exponentially in $\kk$.

For \cref{con:msa:scale-params}, we have $\BB_\kk = \tfrac32$ and
\(
	\AA_\kk
=
	\tfrac13 (\LL_\kk / \LL_{\kk-1})^{\dd-1}
=
	\tfrac13 \LL_{\kk-1}^{(\dd-1)/2}.
\)
Now, $\kk \mapsto \AA_\kk$ is increasing, so $\AA_\kk \ge \AA_1 = \tfrac13 \LL_0^{(\dd-1)/2} \ge 8$ as $\LL_0 \ge 24$ and $\dd \ge 3$.
Hence, $1 < \tfrac32 = \BB_{\kk+1} \le \tfrac12 \AA_\kk$.
The window $10 (\LL_\kk / \LL_{\kk-1})^{2\dd} \le \TT_\kk / \TT_{\kk-1} \le \LL_\kk^{4\dd}$ is non-empty, so a valid $\SEQ\TT$ exists.
Finally, the two displayed conditions clearly hold for $\kk$ large enough, since $\kk \mapsto \LL_\kk$ grows super-exponentially.
\end{Proof}

We now check that $\pp_\kk$ is a legitimate lower bound on $\pr{\pers*\kk}$.

\begin{lem}%[Probability of Persistence]
\label{res:sur:params:3:pers}
	For all sufficiently large $\LL_0 \in \mbn$,
	we have
	\[
		\pr{\pers*\kk}
	\ge
		\pp_\kk
	\Qforall
		\kk \in \mbn.
	\]
\end{lem}

\begin{Proof}
\cref{res:msa:find:3:vol-prob} implies that the probability that a \scale\kk configuration is weakly expandable is at least $2 \pp_\kk$.
Our scales grow super-exponentially, so $\LL_\kk \ge 3^{100\kk}$ if $\LL_0$ is sufficiently large.
Thus, \cref{res:sur:grow:many-good-steps} says that the first $\MM'_\kk$ steps have good evolution \whp, so at least $\tfrac12$.
Weak expandability and good evolution together imply persistence, as in the proof of \cref{res:msa:long-surv}.
They are independent, since good evolution does not depend on the initial configuration.
Hence, $\pr{\pers*\kk} \ge 2 \pp_\kk \cdot \tfrac12 = \pp_\kk$.
\end{Proof}

Next, we verify the two necessary conditions.

\begin{lem}%[Error Probability]
\label{res:sur:params:3:prob}
	For all $\kk \in \mbn$ sufficiently large,
	we have
	\[
		\SS_{\kk+1}
	\le
		\MM'_\kk \TT_\kk
	\Qand
		\qq'_\kk
	\le
		4 \dd^2 \LL_{\ff(\kk)}^{\dd+2} \NN_\kk^{\dd+1} \expb{ - \LL_\kk^{\dd-1.01} }
	\le
		\expb{ - \LL_\kk }.
	\]
	In particular,
	\(
		\sumt{\kk \in \mbn}
		\qq'_\kk
	<
		\infty.
	\)
\end{lem}

\begin{Proof}
For the second inequality,
we apply \cref{res:sur:grow:prob:trans}, with $\ell \cq \ff(\kk)$ as there, which is valid by \cref{res:sur:params:3:pers};
it suffices to show that
\[
	(\LL_\ell / \LL_\kk)^{\dd-1} \pp_\kk
\ge
	\LL_\kk^{\dd-1}.
\]
But, $\LL_\ell = \exp{ \LL_\kk^{1.01} }$,
so this clearly dominates and the inequality holds.
By \cref{con:msa:scale-params},
\begin{align*}
	\log \TT_n
&
\le
	\log \TT_{n-1}
+	4 \dd \log \LL_n
\\&
\le
	\log \TT_0
+	4 \dd
	\sumt{j=1}[n]
	\log \LL_j
\le
	\log \TT_0
+	12 \dd \log \LL_n
\Quad{for all}
	n \in \mbn,
\end{align*}
since
\(
	\log \LL_j / \log \LL_n
=
	\rbr{\tfrac23}{}^{n-j};
\)
hence,
\[
	\log\rbb{ \LL_{\ff(\kk)} \TT_{\ff(\kk)} }
\asymp
	\log \LL_{\ff(\kk)}
\ll
	\log \LL_{\ff(\kk+1)}
\asymp
	\log \NN_\kk.
\]
It thus suffices to show that
\(
	\LL_\kk^{\dd-1.02}
\gg
	\log \NN_\kk
\)
to establish the other two inequalities.
We have
\[
	\log \NN_\kk
\le
	\log \LL_{\ff(\kk+1)}
=
	\LL_{\kk+1}^{1.01}
=
	\LL_\kk^{1.5 \cdot 1.01}
\ll
	\LL_\kk^{1.99}
\le
	\LL_\kk^{\dd-1.01}
\]
as $\dd \ge 3$.
The remainder of the proof is just simple computations.
\end{Proof}

We have thus established local survival in dimension $\dd \ge 3$.
We emphasise again that we did not need to take the initial spatial length $\LL_0$ to depend on $\eps$; we only needed $\kk_0$ to depend on $\eps$.
Thus, we may take the recovery rate $\mu$ to be sufficiently small independently of $\eps$.

\begin{Proof}[Proof of \cref{res:intro:main:local-survival} when $\dd \ge 3$]
This is an immediate consequence of \cref{res:sur:grow:local-survival}:
\begin{itemize}[topsep=\smallskipamount, noitemsep]
	\item 
	\cref{res:sur:params:3:valid} verifies \cref{con:msa:scale-params} on the choice of scales;
	
	\item 
	\cref{res:sur:params:3:pers} gives $\pr{\pers*\kk} \ge \pp_\kk$ and \cref{res:sur:params:3:prob} gives the other two conditions.
\end{itemize}

It actually suffices to consider only $\mbz^3 \subseteq \mbz^\dd$, choosing three coordinates arbitrarily.
Holding the remaining coordinates empty, the process on this $3$-plane is dominated by the full process, so survival in the subset implies survival in the full space.
Thus, we need only take $\mu$ small enough to ensure survival in the specific case $\dd = 3$, and then survival holds for arbitrary $\dd \ge 3$.
\end{Proof}

\section*{Bibliography}
\addcontentsline{toc}{section}{Bibliography}

%\nocite{*}
\renewcommand{\bibfont}{\sffamily}
%\renewcommand{\bibfont}{\sffamily\small}
%\renewcommand{\bibfont}{\small}
%\appto\bibfont{\sffamily\small}
\printbibliography[heading=none]

%\appendix

\end{document}